\documentclass[11pt,letterpaper]{amsart}

\usepackage{tikz}
\usetikzlibrary{arrows.meta}
\usepackage{url}
\usepackage{graphicx}

\usepackage{amssymb}
\usepackage[T1]{fontenc}
\usepackage{mathscinet}
\usepackage{enumitem}

\usepackage[T1]{fontenc}
\usepackage{lmodern}

\definecolor{edgeOne}{HTML}{0072B2}
\definecolor{edgeTwo}{HTML}{D55E00}
\definecolor{edgeThree}{HTML}{009E73}

\tikzset{
 vertex/.style={
 circle,
 draw=black,
 fill=white,
 text=black,
 line width=.55pt,
 minimum size=4.4mm,
 inner sep=0pt,
 font=\small
 },
 chosen/.style={
 fill=black,
 text=white
 },
 hyperedge/.style={
 line width=1pt,
 fill opacity=.085,
 draw opacity=1
 },
 first edge/.style={
 hyperedge,
 draw=edgeOne,
 fill=edgeOne
 },
 second edge/.style={
 hyperedge,
 draw=edgeTwo,
 fill=edgeTwo,
 dash pattern=on 4pt off 2.2pt
 },
 third edge/.style={
 hyperedge,
 draw=edgeThree,
 fill=edgeThree,
 dash pattern=on 4pt off 2pt on .8pt off 2pt
 }
}

\newcommand{\Fpanel}[4]{%
 \ifnum#1=1\relax\else
 \path[
 first edge,
 rotate around={60.255:(-.8,.5)}
 ]
 (-.8,.5) ellipse[
 x radius=2.36cm,
 y radius=.76cm
 ];
 \node[text=edgeOne] at (-1.48,1.65) {$e_1$};
 \fi

 \ifnum#1=2\relax\else
 \path[
 second edge,
 rotate around={-60.255:(.8,.5)}
 ]
 (.8,.5) ellipse[
 x radius=2.36cm,
 y radius=.76cm
 ];
 \node[text=edgeTwo] at (1.48,1.65) {$e_2$};
 \fi

 \ifnum#1=3\relax\else
 \path[third edge]
 (0,-.9) ellipse[
 x radius=2.25cm,
 y radius=.62cm
 ];
 \node[text=edgeThree] at (0,-1.76) {$e_3$};
 \fi

 \foreach \v/\x/\y in {
 1/-.27/1.9,
 2/.27/1.9,
 3/-1.87/-.9,
 4/-1.33/-.9,
 5/1.33/-.9,
 6/1.87/-.9
 }{
 \node[vertex] (v\v) at (\x,\y) {$\v$};
 }

 \foreach \v in {#2}{
 \node[vertex,chosen] at (v\v) {$\v$};
 }

 \node at (0,-2.22) {#3};
 \node at (0,-2.70) {$\tau=#4,\qquad T=\{#2\}$};
}

\allowdisplaybreaks%

{\theoremstyle{plain}%
 \newtheorem{theorem}{Theorem}
 
 \newtheorem{lemma}{Lemma}%
}
{\theoremstyle{remark}
\newtheorem{remark}{Remark}
}
{\theoremstyle{definition}
\newtheorem{definition}{Definition}
\newtheorem{example}{Example}
}

\title[On a problem of Erd\H{o}s and Tuza]{On a problem of Erd\H{o}s and Tuza concerning hypergraph transversals}
\author{John M.\ Campbell}
\address{Department of Mathematics and Statistics, Dalhousie University,
Halifax, NS B3H 4R2, Canada}
\email{jh241966@dal.ca}
 


\begin{document}

\begin{abstract}
 Erd\H{o}s and Tuza [\emph{Graph theory, combinatorics, and algorithms, {V}ol.\ 1, 2 ({K}alamazoo, {MI}, 1992)}] asked whether every 
 connected 4-uniform hypergraph with $n$ vertices and $m$ edges has a transversal of size at most $\frac{3}{14}(n + m) + o(n + m)$, 
 with the error term uniform over all such hypergraphs. A construction Erd\H{o}s and Tuza introduced shows that no smaller leading 
 coefficient is possible, and they left open the question as to whether or not the connected asymptotic transversal constant $q(4)$ 
 equals $\frac{3}{14}$. This problem was also given as an open problem by Bujtás et al.\ in 2012 [\emph{European J.\ Combin.}], and this 
 problem seems to have remained open. We succeed in solving this problem in the affirmative. Moreover, we prove
 the stronger result whereby 
 $$ 14 \tau(H) \leq 3 \big( n(H) + m(H) \big) + 1$$
 for each finite and connected 4-uniform hypergraph $H$, 
 with equality holding for infinitely many such hypergraphs.
 \end{abstract}

\maketitle

\section{Introduction}
 A \emph{hypergraph} is a pair $H = (V, E)$, where $V$ is a finite set of vertices and $E$ is a set of nonempty subsets of $V$, which are 
 referred to as \emph{hyperedges} (or simply as \emph{edges}). A hypergraph $H = (V, E)$ is said to be \emph{connected} if: For all $u$ 
 and $v$ in $V$, there exist vertices $w_0$, $w_1$, $\ldots$, $w_t$ and hyperedges $e_1$, $e_2$, $\ldots$, $e_t \in E$ such that 
 $w_0 = u$, $w_t = v$, $w_{i-1} \neq w_{i}$ for all $i \in \{ 1, 2, \ldots, t \}$, and $\{ w_{i-1}, w_{i} \} \subseteq e_{i}$ for all $i \in 
 \{ 1, 2, \ldots, t \}$. When $u=v$, we permit $t=0$. 
 For an integer $k > 0$, a hypergraph $H = (V, E)$ is said to be \emph{$k$-uniform} if $|e| = k$ for each $e \in E$. 
 A \emph{transversal} of a hypergraph $ H = (V, E) $ is a subset $T\subseteq V$ such that \(T\cap e\neq\varnothing\) for every 
 hyperedge $e \in E$. The purpose of this paper is to solve a problem that concerns transversals of connected 4-uniform hypergraphs 
 and that was posed by Erd\H{o}s and Tuza in 1995 \cite{ErdosTuza1995} and that seems to have remained open. 
 This problem was also highlighted as an open problem in 2012 by Bujtás et al.\ \cite{BujtasHenningTuza2012}. 

 We henceforth let it be understood that hypergraphs are finite, simple, and 4-uniform unless otherwise stated. For a hypergraph $H$, the 
 \emph{transversal number} $\tau(H)$ is the minimum cardinality of a transversal. We also adopt the notational conventions such that 
\begin{equation}\label{nHmHsH}
 n(H) = |V(H)|, \ \ 
 m(H) = |E(H)|, \ \ \text{and} \ \ s(H) = n(H) + m(H). 
\end{equation} 
 Erd\H{o}s and Tuza \cite{ErdosTuza1995} considered the problem of determining the smallest constant $q(4)$ for which a single function 
 $f = o(s)$ satisfies 
\begin{equation}\label{tauHgeneral}
 \tau(H) \leq q(4) s(H) + f(s(H)) 
\end{equation}
 for each connected 4-uniform hypergraph. This was left as an open problem, and, 
 as suggested above, this problem was also given as an open problem by Bujtás et al.\ \cite{BujtasHenningTuza2012}. Based on extant 
 publications referencing Erd\H{o}s and Tuza's work \cite[p.\ 98]{BresarHenningKlavzarRall2021} \cite{Alameda2021,
BujtasHenningTuza2012,BujtasHenningTuza2016,ChenChen2024,HenningLowenstein2012,HenningYeo2021incollection,
HenningYeo2021another,HenningYeo2021article,HenningYeo2025,LuWang2024,MariettiTesta2008DCG,MariettiTesta2008EJC,
VazquezAvila2026,Wu2023}, it seems that this problem has remained open. An explicit construction given by Erd\H{o}s and Tuza
 implies the lower bound $q(4) \geq \frac{3}{14}$. In this paper, we succeed, by building on our extensive interactions with GPT-6 Astra Pro, 
 in proving that $q(4) = \frac{3}{14}$. 

\subsection{Background}
 Selected upper bounds for $\tau(H)$, for 4-uniform hypergraphs $H$, that have been established are recorded in Table 
 \ref{tablehistory}. 
 Some of the derivations of these bounds warrant further explanations, as below. 

 The second bound follows from the corresponding bound for the game transversal number $\tau_g(H)$ established by 
 Bujt\'as et al.~\cite{BujtasHenningTuza2017}, since $\tau(H)\leq\tau_g(H)$. 

 The construction used in the proof of Lemma 6 of Henning and Yeo \cite{HenningYeo2017Fractional}
 gives the bound involving \(\rho\) in 
 Table 
 \ref{tablehistory}. Indeed, for any \(4\)-uniform hypergraph \(H\), choose each vertex independently with probability \(p\in(0,1)\), and then add one vertex from each hyperedge missed by the chosen set. The resulting transversal \(T\) satisfies
\[
\tau(H)\leq \mathbb{E}[|T|]\leq pn+m(1-p)^4.
\]
Taking \(p=\rho\), where \(\rho=(1-\rho)^4\) and \(0<\rho<1\), gives \(\tau(H)\leq\rho(n+m)\), without any regularity or connectedness assumption.

 The bound involving $\frac{4}{17}$ in Table 
 \ref{tablehistory} follows from Henning and Yeo’s Theorem 6 \cite{HenningYeo2021Affine} 
 by selecting a triple from each hyperedge so that their union has minimum cardinality.

 Past results involving the leading coefficient $\frac{3}{14}$ in a relation as in \eqref{tauHgeneral} require, to the best of our knowledge, 
 additional conditions (beyond the conditions associated with the value of $q(4)$). Notably, Henning and Yeo \cite{HenningYeo2024} 
 record earlier bounds implying $\tau(H) \leq \frac{3}{14}(n + m)$ for 4-uniform hypergraphs
 that are 3-regular or that satisfy $n = m$. 

 \begin{table}[t]
\centering

 \begin{tabular}{ | l | l | l | }
 \hline 
 Bound & Leading coefficient & Reference(s) \\
 \hline 
$\tau(H) \leq \frac{2}{7}(n+m)$ & $0.285714\ldots$ & Consequence of \cite{HenningYeo2015TotalTransversals} \\
 $ \tau(H) \leq \frac{71}{252}(n+m) $ & $0.281746\ldots$ & \cite{BujtasHenningTuza2017} \\ 
 $\begin{aligned}[c]&\tau(H)\leq \rho(n+m)\\&\rho=(1-\rho)^4,\quad 0<\rho<1\end{aligned}$ & $0.275508\ldots$ & Consequence of \cite{HenningYeo2017Fractional} \\
 $ \tau(H) \leq \frac{1}{4}(n+m) $ & $0.250000\ldots$ & \cite{ChvatalMcDiarmid1992,Tuza1990} \\ 
$\tau(H) \leq \frac{59}{245}(n+m)$ & $0.240816\ldots$ & Consequence of \cite{CaroTuza1991} \\ 
$\tau(H) \leq \frac{5}{21}(n+m)$ & $0.238095\ldots$ & Consequence of \cite{ThomasseYeo2007} \\
$\tau(H) \leq \frac{4}{17}(n+m)$ & $0.235294\ldots$ & Consequence of \cite{HenningYeo2021Affine} \\
$\tau(H) \leq \frac{405}{1729}(n+m)$ & $0.234239\ldots$ & Consequence of \cite{LuWang2024} \\ 
$\tau(H) \leq \frac{43}{189}(n+m)$ & $0.227513\ldots$ & \cite{LoncWarno2013} \\ 
 $\tau(H) \leq \frac{2}{9}(n+m)$ & $0.222222\ldots$ & \cite{LaiChang1990} \\
 $\tau(H) \leq \frac{5}{23}(n+m)+\frac{1}{23}$
 & $0.217391\ldots$ 
 & Consequence of \cite{Stehlik2006,ThomasseYeo2007} \\
 $\tau(H) \leq \frac{3}{14} (n + m) + \frac{1}{14}$ & $0.214285\ldots$ & current paper \\
 \hline 
\end{tabular}

 \ 

\caption{Selected upper bounds for $\tau(H)$ in $4$-uniform hypergraphs $H$. 
 The bounds in the last two rows assume that $H$ is connected. 
 The bound with leading coefficient \(4/17\) is derived under the additional assumptions that \(H\) is linear and that its incidence graph contains no cycle of length six. }\label{tablehistory}
\end{table}

\section{Preliminaries}\label{secprelim}
 Our construction requires some previously established results on hypergraphs, along with some preliminary terminology/notation 
 reviewed below. 

 To begin with, we require the use of a standard counting argument that is often referred to as \emph{Hall's marriage theorem} and that 
 is formulated below. 

\vspace{0.1in}

\noindent {\bf Hall's marriage theorem:} Let $I$ be a finite index set. For each $i \in I$, let $A_i$ be a finite set.   Then there exist pairwise 
 distinct elements $a_i \in A_i$, one for each $i \in I$,  if and only if   $ \left| \bigcup_{i \in J} A_{i} \right| \geq |J| $  for 
  every $J \subseteq I$. 

\begin{definition} 
 A hypergraph is said to be \emph{$\tau$-critical} if deleting any one of its hyperedges results in a strict decrease in the transversal number. 
\end{definition}

\begin{example}\label{exforfirstfig}
 By letting $H$ be the hypergraph such that $V(H) = \{ 1, 2, \ldots, 6 \}$ and such that $E(H) = \{ \{ 1, 2, 3, 4 \}, \{ 1, 2, 5, 6 \}, \{ 3, 4, 5, 
 6 \} \}$, one may verify that $H$ is $\tau$-critical, noting that $\tau(H) = 2$, and this is illustrated in Figure \ref{illustratecritical}. 
\end{example}

\begin{figure}
\begin{center}
\begin{tikzpicture}[
 font=\small,
 line cap=round,
 line join=round
]
 \node[text=edgeOne] at (-.55,3.35)
 {$e_1=\{1,2,3,4\}$};

 \node[text=edgeTwo] at (2.85,3.35)
 {$e_2=\{1,2,5,6\}$};

 \node[text=edgeThree] at (6.25,3.35)
 {$e_3=\{3,4,5,6\}$};

 \begin{scope}
 \Fpanel{0}{1,3}{(a) $ H$}{2}
 \end{scope}

 \begin{scope}[xshift=5.7cm]
 \Fpanel{1}{5}{(b) $ H-e_1$}{1}
 \end{scope}

 \begin{scope}[yshift=-5.8cm]
 \Fpanel{2}{3}{(c) $ H-e_2$}{1}
 \end{scope}

 \begin{scope}[xshift=5.7cm,yshift=-5.8cm]
 \Fpanel{3}{1}{(d) $ H-e_3$}{1}
 \end{scope}

 \node[align=center] at (2.85,-9.20) {
 Filled vertices form a minimum transversal in each panel.\\
 Only the numbered circles are vertices.
 };
\end{tikzpicture}

\caption{\label{illustratecritical} An illustration of a $\tau$-critical hypergraph.}
\end{center}
\end{figure}

\begin{remark}
 If a hypergraph is $\tau$-critical, then deleting any one of its hyperedges necessarily results in a decrease by exactly $1$ in the transversal 
 number. By $\tau$-criticality, the decrease is positive, and, moreover, this decrease is at most $1$, since adjoining a vertex of the deleted 
 hyperedge to a minimum transversal of the remaining hypergraph gives a transversal of the original hypergraph. This is illustrated in 
 Figure \ref{illustratecritical}. 
\end{remark}

\begin{definition}
 The \emph{degree} of a vertex in a hypergraph $H$ refers to the number of hyperedges containing it, and $\Delta(H)$ denotes the 
 maximum vertex degree in a hypergraph. 
\end{definition}

\begin{example}
 For the hypergraph $H$ given in Example \ref{exforfirstfig} and illustrated in Figure \ref{illustratecritical}, we have that $\Delta(H) = 2$. 
\end{example}

 This leads us toward the following previously established results required for our purposes. 

\begin{theorem}\label{establishedHY}
 (Henning and Yeo \cite[Theorem 4]{HenningYeo2016}) If $H$ is a 4-uniform hypergraph such that $\Delta(H) \leq 3$, then 
\begin{equation}\label{HYdisplay} 
 \tau(H) \leq \frac{n(H)}{4} + \frac{m(H)}{6}. 
\end{equation}
\end{theorem}

\begin{example}
 Equality in \eqref{HYdisplay} is obtained for the hypergraph indicated in Example \ref{exforfirstfig} and illustrated in 
 Figure \ref{illustratecritical}. 
\end{example}

\begin{theorem}\label{establishedStehlik}
 (Stehl\'{i}k \cite[Theorem 2]{Stehlik2006}) Suppose that $H$ is a connected $\tau$-critical hypergraph with 
 at least one hyperedge and no isolated vertices. Then 
\begin{equation}\label{displayStehlik} 
 m(H) \geq 2 \tau(H) - 1. 
\end{equation}

\end{theorem}

\begin{example}
 We again attain equality in \eqref{displayStehlik} via the hypergraph $H$ indicated in Example \ref{exforfirstfig} and illustrated
 in Figure \ref{illustratecritical}. 
\end{example}

\section{Outline}
 Informally, the value $\frac{3}{14}$ involved in our construction and in Erd\H{o}s and Tuza's problem \cite{ErdosTuza1995} can be 
 understood from the cost of connecting copies of the hypergraph in Example~\ref{exforfirstfig}.  
       Our      construction relies, in large part, upon 
    the following definition.

\begin{definition}\label{defectenvironment}
 For a connected hypergraph $C$, define
\begin{equation}\label{definesigma}
 \sigma(C) = 3 s(C) + 1 - 14 \tau(C). 
\end{equation}
 We refer to the value on the right of \eqref{definesigma} as the \emph{defect} of $C$. 
\end{definition}

\begin{example}
 For the hypergraph $H$ illustrated in Figure \ref{illustratecritical}, we find that $\sigma(H) = 0$, with $n(H) = 6$, $m(H) = 3$, 
 and $\tau(H) = 2$. 
\end{example}

   This leads us to the following informal and rough outline of our main proof technique,      given in a ``backwards'' way, starting with the  
  desired result, and describing (in reverse order) the main 
 ``ingredients'' or tools required in the derivation of this main result. 

 \ 

\noindent $\bullet$ Our main result,      i.e.,  Theorem \ref{thm:main},       which solves the Erd\H{o}s--Tuza problem concerning $q(4)$  
  \cite{ErdosTuza1995} in the affirmative, 
      is    equivalent to the following: 
 Every finite connected \(4\)-uniform hypergraph has nonnegative 
 defect, and zero defect is attained by such hypergraphs of arbitrarily large size.

  \ 

\noindent $\bullet$ Once a hypothetical negative-defect counterexample     has been reduced to three zero-defect components,     Lemma  
  \ref{lem:four-constraints} lets us choose minimum transversals of those components whose union 
 also meets all four deleted edges.

 \ 

\noindent $\bullet$ Lemma~\ref{lemmaroman}   allows us to choose, in each of the three components,    a minimum transversal containing  
  any prescribed vertex,
meeting any two prescribed two-element subsets, or
containing a prescribed vertex and meeting a prescribed
three-element subset.

 \ 
 
\noindent $\bullet$ If the negative-defect counterexample
$H$ is chosen with $s(H)$ as small as possible,
Lemma~\ref{Mlemma} shows that any remaining component
containing a vertex that belongs to no minimum transversal
has defect at least $4$, so every vertex of a zero-defect
component belongs to a minimum transversal.
    
 \ 

\noindent $\bullet$ For the same counterexample $H$,
Lemma~\ref{lemmaboundNU} shows that, if the deleted vertex
has degree $d$, at most $d-1$ of the remaining components
have a minimum transversal that meets one of the deleted
edges.

 \ 

\noindent $\bullet$ Since $H$ is $\tau$-critical,  Lemma~\ref{fromestablished}, which combines the  Henning--Yeo and Stehl\'{\i}k 
  bounds, shows that $H$  must have a vertex of degree at least four, as otherwise  $\sigma(H)\geq0$.

 \section{Main construction}

\begin{lemma}\label{fromestablished}
 Suppose that $H$ is a hypergraph that is connected, 4-uniform, $\tau$-critical, 
 and that satisfies $\Delta(H) \leq 3$. Then $\sigma(H) \geq 0$.
\end{lemma}

\begin{proof}
 We henceforth assume that $H$ has at least one hyperedge, since, otherwise, it would be the case that $\tau(H) = 0$, which, in turn, 
 and from \eqref{definesigma}, would give us that $\sigma(H) = 3 n(H) + 1 \geq 0$. 
 Since $H$ is connected and has at least one hyperedge, it follows that $H$ does not
 have any isolated vertices, so that the Henning--Yeo and Stehl\'{i}k inequalities given 
 in Theorems \ref{establishedHY} and \ref{establishedStehlik} 
 provide the relations such that 
\begin{align*}
 14 \tau(H)
 & = 12 \tau(H) + 2 \tau(H) \\ 
 & \leq 3 n(H) + 2 m(H) + m(H) + 1 \\ 
 & = 3 s(H) + 1,
\end{align*}
 and hence $\sigma(H) \geq 0$, 
 recalling that $s(H) = |V(H)| + |E(H)|$ from \eqref{nHmHsH}. 
\end{proof}

\begin{definition}\label{definecritical}
 Let $c$ and $d$ be positive integers. Let $V_1$, $V_2$, $\ldots$, $V_c$ denote pairwise disjoint finite sets. For each $i \in \{ 1, 2, \ldots, 
 c \}$, let $\mathcal{T}_{i}$ denote a nonempty family of subsets of $V_{i}$. Let $P_{1}$, $P_{2}$, $\ldots$, $P_{d}$
 be subsets of $\bigcup_{i=1}^{c} V_{i}$.
 The family $\{ P_{1}, P_{2}, \ldots, P_{d} \}$ is then said to be \emph{critical} relative 
 to $\{ \mathcal{T}_{1}, \mathcal{T}_{2}, \ldots, \mathcal{T}_{c} \}$ if the following 
 conditions hold: 

\begin{enumerate}[label=\textup{(\roman*)}]

\item There is no choice of $T_{i} \in \mathcal{T}_{i}$ for each $i \in \{ 1, 2, \ldots, c \}$ satisfying 
 $
 \left( \bigcup_{i=1}^{c} T_{i} \right) \cap P_{j} \neq \varnothing 
 $ for each $j \in \{ 1, 2, \ldots, d \}$; and 

\item For each $j \in \{ 1, 2, \ldots, d \}$, 
 there is a choice $T_{i}^{(j)} \in \mathcal{T}_{i}$
 for each $i \in \{ 1, 2, \ldots, c \}$ whereby
 $ 
 \left( \bigcup_{i=1}^{c} T_{i}^{(j)} \right) \cap P_{\ell} \neq \varnothing 
 $ 
 for each $\ell \in \{ 1, 2, \ldots, d \} \setminus \{ j \}$.

\end{enumerate}

\end{definition}

\begin{example}\label{criticalex}
 We illustrate Definition \ref{definecritical} in a way that also illustrates our hypergraph construction to be introduced
 and applied later in this paper. 
 For this illustration, each expression of the form $\mathcal{T}_{i}$ consists 
 of minimum transversals of a 4-uniform hypergraph, 
 and each expression of the form $P_j$ has four vertices. 
 Explicitly, we let $c = 2$ and $d = 4$, 
 with $V_{1} = \{ 1, 2, 3, 4 \}$, $V_{2} = \{ 5, 6, 7, 8 \}$, 
 and $\mathcal{T}_{i} = \{ \{ v \} : v \in V_{i} \}$ for $i \in \{ 1, 2 \}$. 
 We thus have that $\mathcal{T}_{i}$ is the family of minimum transversals of the hypergraph
 $H_{i} = (V_i, \{ V_i \})$ for $i \in \{ 1, 2 \}$. 
 We also define $P_1 = \{ 1, 2, 5, 6 \}$, $P_{2} = \{ 1, 2, 7, 8 \}$, 
 $P_{3} = \{ 3, 4, 5, 6 \}$, and $P_{4} = \{ 3, 4, 7, 8 \}$, 
 and we may verify that the conditions in Definition \ref{definecritical} are satisfied. 
 We then form the hypergraph $H$ 
 with $V(H) = V_{1} \cup V_{2}$
 and $E(H) = \{ V_{1}, V_{2}, P_{1}, P_{2}, P_{3}, P_{4} \}$, and this is illustrated in 
 Figure \ref{illustratesix}. 
\end{example}

\begin{figure}
\begin{center}

\begingroup
\definecolor{CFBlue}{HTML}{0072B2}
\definecolor{CFOrange}{HTML}{D55E00}
\definecolor{CFGreen}{HTML}{009E73}
\definecolor{CFPurple}{HTML}{AA4499}

\tikzset{
 cf vertex/.style={circle,draw=black,fill=white,text=black,
 line width=.5pt,minimum size=4.2mm,inner sep=0pt,
 font=\footnotesize},
 cf chosen/.style={fill=black,text=white},
 cf base/.style={draw=black!65,fill=black!10,
 fill opacity=.35,draw opacity=1,line width=.8pt},
 cf hyperedge/.style={line width=.9pt,fill opacity=.075,
 draw opacity=1},
 cf p1/.style={cf hyperedge,draw=CFBlue,fill=CFBlue},
 cf p2/.style={cf hyperedge,draw=CFOrange,fill=CFOrange,
 dash pattern=on 4pt off 2pt},
 cf p3/.style={cf hyperedge,draw=CFGreen,fill=CFGreen,
 dash pattern=on 4pt off 1.8pt on .7pt off 1.8pt},
 cf p4/.style={cf hyperedge,draw=CFPurple,fill=CFPurple,
 dash pattern=on 1.2pt off 1.6pt},
 cf label/.style={fill=white,fill opacity=.93,text opacity=1,
 inner sep=1pt,font=\small}
}

\newcommand{\CFpanel}[4]{%
 \path[cf base] (0,1) ellipse[x radius=2.1cm,y radius=.5cm];
 \path[cf base] (0,-1) ellipse[x radius=2.1cm,y radius=.5cm];

 \ifnum#1<5\relax
 \ifnum#1=1\relax\else
 \path[cf p1] (-1.45,0)
 ellipse[x radius=.62cm,y radius=1.6cm];
 \fi
 \ifnum#1=2\relax\else
 \path[cf p2,rotate around={-34.5923:(0,0)}] (0,0)
 ellipse[x radius=2.55cm,y radius=.67cm];
 \fi
 \ifnum#1=3\relax\else
 \path[cf p3,rotate around={34.5923:(0,0)}] (0,0)
 ellipse[x radius=2.55cm,y radius=.67cm];
 \fi
 \ifnum#1=4\relax\else
 \path[cf p4] (1.45,0)
 ellipse[x radius=.62cm,y radius=1.6cm];
 \fi
 \fi

 \foreach \v/\x/\y in {
 1/-1.70/1, 2/-1.20/1, 3/1.20/1, 4/1.70/1,
 5/-1.70/-1,6/-1.20/-1,7/1.20/-1,8/1.70/-1}{%
 \node[cf vertex] (cfv\v) at (\x,\y) {$\v$};
 }
 \foreach \v in {#2}{%
 \node[cf vertex,cf chosen] at (cfv\v) {$\v$};
 }

 \node[cf label,text=black!70] at (0,1.73) {$V_1$};
 \node[cf label,text=black!70] at (0,-1.73) {$V_2$};
 \ifnum#1<5\relax
 \ifnum#1=1\relax\else
 \node[cf label,text=CFBlue] at (-2.23,0) {$P_1$};
 \fi
 \ifnum#1=2\relax\else
 \node[cf label,text=CFOrange] at (-.55,.38) {$P_2$};
 \fi
 \ifnum#1=3\relax\else
 \node[cf label,text=CFGreen] at (.55,.38) {$P_3$};
 \fi
 \ifnum#1=4\relax\else
 \node[cf label,text=CFPurple] at (2.23,0) {$P_4$};
 \fi
 \fi
 \node at (0,-2.16) {#3};
 \node at (0,-2.57) {$\tau=#4,\qquad T=\{#2\}$};
}

\begin{tikzpicture}[font=\small,line cap=round,line join=round]
 \node[text=black!70] at (0,3.25) {$V_1=\{1,2,3,4\}$};
 \node[text=black!70] at (5.8,3.25) {$V_2=\{5,6,7,8\}$};
 \node[text=CFBlue] at (0,2.82) {$P_1=\{1,2,5,6\}$};
 \node[text=CFOrange] at (5.8,2.82) {$P_2=\{1,2,7,8\}$};
 \node[text=CFGreen] at (0,2.39) {$P_3=\{3,4,5,6\}$};
 \node[text=CFPurple] at (5.8,2.39) {$P_4=\{3,4,7,8\}$};

 \begin{scope}
 \CFpanel{5}{1,5}{(a) $H_1\cup H_2$}{2}
 \end{scope}
 \begin{scope}[xshift=5.8cm]
 \CFpanel{0}{1,3,5}{(b) $H$}{3}
 \end{scope}
 \begin{scope}[yshift=-4.8cm]
 \CFpanel{1}{3,7}{(c) $H-P_1$}{2}
 \end{scope}
 \begin{scope}[xshift=5.8cm,yshift=-4.8cm]
 \CFpanel{2}{3,5}{(d) $H-P_2$}{2}
 \end{scope}
 \begin{scope}[yshift=-9.6cm]
 \CFpanel{3}{1,7}{(e) $H-P_3$}{2}
 \end{scope}
 \begin{scope}[xshift=5.8cm,yshift=-9.6cm]
 \CFpanel{4}{1,5}{(f) $H-P_4$}{2}
 \end{scope}

 \node[align=center,font=\footnotesize,text width=10.6cm,
 anchor=north] at (2.9,-12.67)
 {Filled vertices form a minimum transversal in each panel.\\
 Only numbered circles are vertices; curve crossings are not.};
\end{tikzpicture}
\endgroup

\caption{\label{illustratesix} An illustration associated with Example \ref{criticalex}. 
 }
\end{center}
\end{figure}

\begin{definition}\label{defineusable}
 With the notation of Definition \ref{definecritical}, a vertex $v \in V_{i}$ for $i \in \{ 1, 2, \ldots, c \}$ is said to be \emph{usable} if there 
 is a set $T \in \mathcal{T}_{i}$ such that $v \in T$. 
\end{definition}

\begin{example}
 With the notation of Example \ref{criticalex}, each vertex in $V_{1} \cup V_{2} = \{ 1, 2, \ldots, 8 \}$ is usable, recalling that 
 $\mathcal{T}_{1} = \{ \{ 1 \}, \{ 2 \}, \{ 3 \}, \{ 4 \} \}$ 
 and that $\mathcal{T}_{2} = \{ \{ 5 \}, \{ 6 \}, \{ 7 \}, \{ 8 \} \}$. 
 So, for each $i \in \{ 1, 2 \}$, and for each $v \in V_{i}$, 
 the singleton set $\{ v \}$ is in $\mathcal{T}_{i}$ and contains $v$, 
 so that $v$ is usable. 
 In terms of the hypergraph $H_{i} = (V_i, \{ V_i \})$, 
 each vertex $v \in V_{i}$
 is in the minimum transversal $\{ v \}$ of $H_i$, again with reference to Figure \ref{illustratesix}. 
\end{example}

\begin{definition}\label{defineNU}
 With the notation of Definition \ref{definecritical}, for $U \subseteq \{ 1, 2, \ldots, c \}$, 
 we write $N(U)$ in place of the set of indices $j \in \{ 1, 2, \ldots, d \}$
 such that $V_{i} \cap P_j$ contains a usable vertex for at least
 one $i \in U$. 
\end{definition}

\begin{example}
 With the notation of Example \ref{criticalex}, illustrated in Figure \ref{illustratesix}, each vertex in $V_{1} \cup V_{2}$ is usable. Taking $U = 
 \{ 1 \}$, each index $j \in \{ 1, 2, 3, 4 \}$
 is in $N(U)$, and the same holds for $U = \{ 2 \}$, 
 with $N(\{ 1 \}) = N(\{ 2 \}) = N(\{ 1, 2 \}) = \{ 1, 2, 3, 4 \}$, 
 and these relations may be seen as being illustrated in Figure \ref{illustratesix}(b), 
 in which each of the hyperedges $V_1$ and $V_2$
 shares usable vertices with each set of the form $P_j$. 
 Also observe that $N(\varnothing) = \varnothing$. 
\end{example}

\begin{definition}\label{defineactive}
 With the notation of Definitions \ref{definecritical}--\ref{defineNU}, 
 an index $i \in \{ 1, 2, \ldots, c \}$ is said to be \emph{active} if 
 $ N(\{ i \}) \neq \varnothing$. 
\end{definition}

\begin{example}
 With the notation of Example \ref{criticalex}, the indices $1$ and $2$ are active, with $N(\{ 1 \}) = N(\{ 2 \}) = \{ 1, 2, 3, 
 4 \} \neq \varnothing$. 
\end{example}

\begin{lemma}\label{lemmaboundNU}
 Suppose that $\{ P_{1}$, $ P_{2}$, $ \ldots$, $ P_{d} \}$ is critical relative to $\{ \mathcal{T}_{1}$, 
 $ \mathcal{T}_{2}$, $ \ldots$, $ \mathcal{T}_{c} \}$. Then 
\begin{equation}\label{NUgeqUplus1}
 |N(U)| \geq |U| + 1 
\end{equation}
 for every nonempty subset 
\begin{equation}\label{Usubseteq}
 U \subseteq \{ 1, 2, \ldots, c \}
\end{equation} 
 consisting of active indices. Consequently, there are at most $d - 1$ active indices. 
\end{lemma}

\begin{proof}
 Suppose, to the contrary, that there is a set $U$ such that 
\begin{equation}\label{Unonempty}
 U \neq \varnothing
\end{equation}
 and such that $U$ consists of active indices satisfying 
\begin{equation}\label{contradictNU} 
 |N(U)| \leq |U|. 
\end{equation}
 We then choose such a set $U$ of minimum cardinality. 
 By the minimality of $|U|$, each nonempty proper subset $W \subsetneq U$
 is such that 
\begin{equation}\label{NWlower}
 |N(W)| \geq |W| + 1.
\end{equation}

 If $|U| = 1$, then $U = \{ i \}$ for some index $i$. Since $U$ consists of active indices, we have that $i$ is active, 
 which means, according to Definition \ref{defineactive}, that 
 $N(\{ i \}) \neq \varnothing$, i.e., so that 
 $N(U) = N(\{ i \}) \neq \varnothing$, giving us, in turn, 
 that $|N(U)| \geq 1$, i.e., so that $|N(U)| \geq |U|$. 

 Now, if $|U| \geq 2$, then, for an arbitrary element $i$ in $U$, the minimality of $|U|$
 gives us that 
\begin{align}
\begin{split}
 |N(U)| & \geq |N(U \setminus \{ i \})| \\ 
 & \geq |U \setminus \{ i \}| + 1, 
\end{split}\label{splitNUlower}
\end{align}
 where we have made use of \eqref{NWlower}. 
 From \eqref{splitNUlower}, we obtain that 
 $|N(U)| \geq |U|$. 

 So, regardless of the cardinality of $U$, we have that $|N(U)| \geq |U|$. 
 So, from the assumption in \eqref{contradictNU}, 
 we have that 
\begin{equation}\label{NUequivU} 
 |N(U)| = |U|. 
\end{equation} 

 We proceed to apply the formulation of Hall's marriage theorem given in Section \ref{secprelim}, with $I = U$ and with 
 $A_{i} = N(\{ i \})$ for each $i \in U$. So, for $J \subseteq U$, this leads us to the equality 
\begin{equation}\label{cardcups}
 \left| \bigcup_{i \in J} A_{i} \right|
 = \left| \bigcup_{i \in J} N(\{ i \}) \right|. 
\end{equation}
 Now, according to Definition \ref{defineNU}, the set $N(J)$ consists of indices $j$ 
 for which $V_{i} \cap P_{j}$ contains a usable 
 vertex (according to Definition \ref{defineusable}) for at least one $i \in J$. 
 Now, for a given element $i$ in $J$, the condition
 such that $V_{i} \cap P_{j}$ contains a usable vertex
 is equivalent to $j$ being a member in $N(\{ i \})$, with
\begin{align}
\begin{split}
 j \in N(J)
 & \Longleftrightarrow j \in N(\{ i \}) \ \text{for some} \ i \in J \\ 
 & \Longleftrightarrow j \in \bigcup_{i \in J} N(\{ i \}). 
\end{split}\label{splitarrow}
\end{align}
 So, from \eqref{cardcups} and \eqref{splitarrow} together, we find that 
\begin{equation}\label{cuptoNJ}
 \left| \bigcup_{i \in J} A_{i} \right| = |N(J)|. 
\end{equation}
 Now, observe that it is necessarily the case that 
\begin{equation}\label{NJgeqJ}
 |N(J)| \geq |J|, 
\end{equation}
 since this is immediate for $J = \varnothing$, and since \eqref{NJgeqJ} follows immediately from 
 \eqref{NWlower} for the case whereby 
 $\varnothing \neq J \subsetneq U$, 
 and since the $J = U$ case of \eqref{NJgeqJ}
 holds with equality according to \eqref{NUequivU}. 
 So, from \eqref{cuptoNJ} and \eqref{NJgeqJ} together, we see that 
\begin{equation*}
 \left| \bigcup_{i \in J} A_{i} \right| \geq |J| 
\end{equation*}
 for each $J \subseteq U$. As a consequence, Hall's marriage theorem gives us that: There 
 exist pairwise distinct elements 
 $a_i \in A_i = N(\{ i \})$, one for each $i \in U$. 
 Since elements of the form $a_i$ for $i \in U$
 are pairwise distinct and belong to $N(U)$, 
 the equality of cardinalities in \eqref{NUequivU} implies that 
\begin{equation}\label{NUfamilyai} 
 N(U) = \{ a_{i} : i \in U \}. 
\end{equation} 

 From Definition \ref{defineNU}, the element $a_i$ being a member of $N(\{ i \})$ means that $V_i \cap P_{a_i}$ contains a usable vertex. 
 From the definition of a usable vertex (Definition \ref{defineusable}), we may deduce that:
 For each $i \in U$, 
 the intersection $V_i \cap P_{a_i}$
 contains a vertex $v \in V_i$
 such that there exists a set $S_i \in \mathcal{T}_{i}$
 such that $v \in S_i$. So, we deduce that 
\begin{equation}\label{quanitfyUSi}
 \forall i \in U \, \exists S_{i} \in \mathcal{T}_{i} \ S_i \cap P_{a_{i}} \neq \varnothing.
\end{equation}
 For each \(i\in U\), choose and fix a set \(S_i\in\mathcal T_i\) satisfying \(S_i\cap P_{a_i}\neq\varnothing\).

 Now, let $j \in N(U)$. From \eqref{NUfamilyai}, 
 we see that there exists an index $i_j \in U$
 such that 
\begin{equation}\label{jequalsai0} 
 j = a_{i_{j}}.
\end{equation}
 From \eqref{quanitfyUSi}, 
 we deduce that there exists a set $S_{i_j} \in \mathcal{T}_{i_j}$
 such that $S_{i_{j}} \cap P_{a_{i_{j}}} \neq \varnothing$, and hence, from 
 \eqref{jequalsai0}, the relation such that 
\begin{equation}\label{Si0capPj} 
 S_{i_{j}} \cap P_{j} \neq \varnothing.
\end{equation}
 Moreover, from the inclusion such that $S_{i_{j}} \subseteq \bigcup_{i \in U} S_{i}$, 
 we find that 
\begin{equation}\label{containedbigcup}
 S_{i_{j}} \cap P_{j} \subseteq \left( \bigcup_{i \in U} S_{i} \right) \cap P_{j}. 
\end{equation}
 From \eqref{Si0capPj} and \eqref{containedbigcup} together, we deduce that 
\begin{equation}\label{bigcupcapPj}
 \left( \bigcup_{i \in U} S_{i} \right) \cap P_{j} \neq \varnothing 
\end{equation}
 for each element $j$ in $N(U)$. 

 Recalling the assumption in \eqref{Unonempty}, this gives us that $N(U) \neq \varnothing$, i.e., from \eqref{NUequivU}. We thus fix a 
 member $j_0$ in $N(U)$, 
 and we proceed to make use of our above assumption that $\{ P_{1}$, $ P_{2}$, $ \ldots$, $ P_{d} \}$
 is critical relative to $\{ \mathcal{T}_{1}$, 
 $ \mathcal{T}_{2}$, $ \ldots$, $ \mathcal{T}_{c} \}$.
 Since $j_{0} \in N(U) \subseteq \{ 1, 2, \ldots, d \}$, this and the assumption that 
 $\{ P_{1}$, $ P_{2}$, $ \ldots$, $ P_{d} \}$
 is critical relative to $\{ \mathcal{T}_{1}$, 
 $ \mathcal{T}_{2}$, $ \ldots$, $ \mathcal{T}_{c} \}$ 
 guarantee the existence of 
 sets of the form $T_{i}^{(j_{0})} \in \mathcal{T}_{i}$, with one such set for each $i \in \{ 1, 2, \ldots, c \}$, such that 
\begin{equation}\label{cupfromcritical}
 \left( \bigcup_{i=1}^{c} T_{i}^{(j_0)} \right) \cap P_{\ell} \neq \varnothing 
\end{equation}
 for each element $\ell$ in $\{ 1, 2, \ldots, d \} \setminus \{ j_{0} \}$. 

For each $i\in\{1,2,\ldots,c\}$, define $T_i\in\mathcal{T}_i$ by
\begin{equation}\label{Ticases}
T_i = 
\begin{cases}
S_i, & \text{if } i\in U,\\[2mm]
T_i^{(j_0)}, & \text{if } i\in\{1,2,\ldots,c\}\setminus U.
\end{cases}
\end{equation}
 Since $T_i = S_i$ for each member $i$ of $U$, we have, by making use of 
 \eqref{Usubseteq}, \eqref{bigcupcapPj}, and \eqref{Ticases}, that 
\begin{align*}
 \varnothing
 & \neq \left( \bigcup_{i \in U} S_{i} \right) \cap P_{j} \\
 & \subseteq \left( \bigcup_{i \in U} T_{i} \right) \cap P_{j} \\
 & \subseteq \left( \bigcup_{i=1}^{c} T_{i} \right) \cap P_{j}
 \end{align*}
 for each member $j$ of $N(U)$. 

 Now, let 
\begin{equation}\label{ellin12dotsd} 
 \ell \in \{ 1, 2, \ldots, d \} \setminus N(U). 
\end{equation} 
 We claim that 
\begin{equation}\label{allTicapPell}
 \forall i \in U \ T_i^{(j_0)} \cap P_{\ell} = \varnothing, 
\end{equation} 
 letting $j_0$ denote, as above, the same fixed element in $N(U)$. By way of contradiction, suppose that $\exists i \in U \ T_i^{(j_0)} \cap 
 P_{\ell} \neq \varnothing$. Choose such an index $i \in U$, along with a vertex $v \in T_{i}^{(j_0)} \cap P_{\ell}$. 
 Since $T_{i}^{(j_0)} \in \mathcal{T}_{i}$ and $T_{i}^{(j_0)} \subseteq V_i$, 
 the vertex $v$ is usable according to Definition \ref{defineusable}. 
 So, since $v$ is usable and belongs to $V_i \cap P_{\ell}$, 
 Definition \ref{defineNU} then would give 
 us that $\ell \in N(U)$, contradicting \eqref{ellin12dotsd}. 

 Since $j_{0} \in N(U)$ and since $\ell \not\in N(U)$ (for $\ell$ as above and as in \eqref{ellin12dotsd}), we have that $\ell \neq j_{0}$. This 
 and \eqref{ellin12dotsd}
 together give us that $\ell \in \{ 1, 2, \ldots, d \} \setminus \{ j_{0} \}$. In turn, 
 from \eqref{cupfromcritical} and \eqref{allTicapPell} together, we obtain that 
\begin{align}
\begin{split}
 \varnothing
 & \neq \left( \bigcup_{i=1}^{c} T_{i}^{\left( j_{0} \right)} \right) \cap P_{\ell} \\ 
 & = \left( \bigcup_{i \in \{ 1, 2, \ldots, c \} \setminus U } T_{i}^{\left( j_{0} \right)} \right) \cap P_{\ell}. 
\end{split}\label{splitforTi}
\end{align}
 From the definition in \eqref{Ticases} along with the relations shown in 
 \eqref{splitforTi}, we find that 
\begin{align*}
 \varnothing
 & \neq \left( \bigcup_{i \in \{ 1, 2, \ldots, c \} \setminus U } T_{i}^{\left( j_{0} \right)} \right) \cap P_{\ell} \\ 
 & = \left( \bigcup_{i \in \{ 1, 2, \ldots, c \} \setminus U } T_{i} \right) \cap P_{\ell} \\ 
 & \subseteq \left( \bigcup_{i=1}^{c} T_{i} \right) \cap P_{\ell} 
\end{align*}
 for each element $\ell \in \{ 1, 2, \ldots, d \} \setminus N(U)$. This and our previous result such that $ \left( \bigcup_{i=1}^{c} T_{i} 
 \right) \cap P_{j} \neq \varnothing $ for all $j \in N(U)$ thus give us that 
 $ \left( \bigcup_{i=1}^{c} T_{i} \right) \cap P_{j} \neq \varnothing $
 for all $j \in \{ 1, 2, \ldots, d \}$. We thus find that this contradicts condition (i) in Definition \ref{definecritical}. 
 So, our hypothesis that $\{ P_{1}$, $ P_{2}$, $ \ldots$, $ P_{d} \}$ is critical relative to $\{ \mathcal{T}_{1}$, 
 $ \mathcal{T}_{2}$, $ \ldots$, $ \mathcal{T}_{c} \}$ is thus contradicted. 
 This contradiction shows that no nonempty subset $U \subseteq \{ 1, 2, \ldots, c \}$
 consisting of active indices can satisfy $|N(U)| \leq |U|$, and hence
 the desired relation in \eqref{NUgeqUplus1}
 holding for every such $U$ (since the given cardinalities are integers). 
 Finally, if $A \subseteq \{ 1, 2, \ldots, c \}$ denotes the set of active indices, then either $A = \varnothing$, 
 or $|A| + 1 \leq |N(A)| \leq d$. So, in either case, the relation $|A| \leq d-1$ holds, recalling 
 that $d \geq 1$.
\end{proof}

\begin{remark}
 With regard to the proof of 
 Lemma \ref{lemmaboundNU} above, a related combination of Hall's theorem and $\tau$-criticality
 appears in Lemma 4 and in Claim 6 of the proof of Theorem 7 in the work of Henning et al.\ \cite{HenningLowensteinYeo2023}. 
\end{remark}
 
 For Lemmas \ref{Mlemma} and \ref{lemmaroman}, fix an integer \(M\) such that \(\sigma(K)\geq0\) for every connected \(4\)-uniform 
 hypergraph \(K\) satisfying \(s(K)<M\). This hypothesis holds if \(M=s(H)\), where \(H\)
is a connected \(4\)-uniform hypergraph with \(\sigma(H)<0\) for which
\(s(H)\) is as small as possible.

\begin{lemma}\label{Mlemma}
 Let $C$ denote a connected and 4-uniform hypergraph such that $s(C) \leq M$. If there is a vertex of $C$ that belongs to no minimum 
 transversal, then $\sigma(C) \geq 4$.
\end{lemma}

\begin{proof}
 Let $v \in V(C)$ be a vertex that belongs to no minimum transversal of $C$. Let $C_1$, $C_2$, $\ldots$, $C_r$ denote the connected 
 components of the hypergraph
 obtained from $C$ by deleting $v$ and every hyperedge containing $v$, retaining any resulting isolated vertices. 
 If $r = 0$, then $C$ consists of the single isolated vertex $v$ and $\sigma(C) = 4$, 
 so the desired conclusion holds; hence we may assume that $r \geq 1$. 

 For each $i \in \{ 1, 2, \ldots, r \}$, the hypergraph $C_i$, by definition, is connected.
 Moreover, since the components of the form $C_i$ are obtained by deleting every hyperedge containing $v$
 in its entirety, each component of the form $C_i$ is 4-uniform, as this is inherited from $C$ being 4-uniform. 
 From the definition of $s$ in \eqref{nHmHsH}, 
 along with how $C_i$ and $M$ are defined, it is immediate
 that $s(C_i) < s(C) \leq M$. Moreover, the above assumption on $M$ preceding the current lemma
 gives us that $\sigma(C_i) \geq 0$. From Definition \ref{defectenvironment}, summing inequalities of the form $\sigma(C_i) \geq 0$ 
 over all possible components
 gives rise to the relation 
\begin{equation}\label{14sumtau} 
 14 \sum_{i=1}^{r} \tau(C_{i}) \leq 3 \sum_{i=1}^{r} s(C_i) + r. 
\end{equation}
 Since the deletion of $v$ removes exactly one vertex and $\deg_C(v)$
 hyperedges, with all resulting isolated vertices retained, we have (recalling the definition of $s$ in \eqref{nHmHsH}) that 
\begin{equation}\label{sumsCi} 
 \sum_{i=1}^{r} s(C_{i}) = s(C) - 1 - \deg_C(v). 
\end{equation}
 Now, since $C$ is connected, each component $C_i$ necessarily contains a vertex belonging to a hyperedge of $C$ that contains $v$. 
 Moreover, since each such hyperedge
 contains exactly three vertices other than $v$, we see that 
\begin{equation}\label{rleq3deg} 
 r \leq 3 \deg_C(v). 
\end{equation}
 Now, we adjoin $v$ to the union of a minimum transversal from each $C_i$, 
 thus producing a transversal $T$ of $C$ containing $v$. 
 Since we chose $v$ to be such that $v$ belongs to no minimum transversal of $C$, 
 our transversal $T$ is such that 
 $ \tau(C) + 1 \leq 1 + \sum_{i=1}^{r} \tau(C_{i})$, 
 and hence the relation 
\begin{equation}\label{tauCleqsum} 
 \tau(C) \leq \sum_{i=1}^{r} \tau(C_{i}). 
\end{equation}
 A combined application of \eqref{14sumtau}, \eqref{sumsCi}, 
 \eqref{rleq3deg}, and \eqref{tauCleqsum} then gives us that 
\begin{align*}
 14 \tau(C) 
 & \leq 14 \sum_{i=1}^{r} \tau(C_{i}) \\ 
 & \leq 3 \big( s(C) - 1 - \deg_{C}(v) \big) + r \\ 
 & \leq 3 s(C) - 3, 
\end{align*} 
 so that $\sigma(C) = 3 s(C) + 1 - 14 \tau(C) \geq 4$, as desired.
\end{proof}

\begin{lemma}\label{lemmaroman}
 Let $C$ be a connected and 4-uniform hypergraph such that 
\begin{equation}\label{sigmaCvanish}
 \sigma(C) = 0 
\end{equation}
 and 
\begin{equation}\label{sCplus9}
 s(C) + 9 < M. 
\end{equation} 
 Then the family of minimum transversals of $C$ is such that: 

\begin{enumerate}[label=\textup{(\roman*)}]

\item Each vertex belongs to a minimum transversal; 

\item For any two-element subsets $A, B \subseteq V(C)$, there is a minimum transversal that meets
 both $A$ and $B$; and 

\item For any vertex $u$ and any three-element set $S \subseteq V(C)$, 
 there is a minimum transversal that contains $u$ and meets $S$. 

\end{enumerate}

\end{lemma}
 
\noindent \emph{Proof of (i).} By way of contradiction, suppose that there were a vertex belonging to no minimum transversal. 
 The relation in \eqref{sCplus9} implies that $s(C) \leq M$, 
 but then all of the required conditions for Lemma \ref{Mlemma}
 would be satisfied, so that 
 $\sigma(C) \geq 4$, contradicting the vanishing hypothesis in \eqref{sigmaCvanish}. 
 This proves property (i) above. 

 \ 

\noindent \emph{Proof of (ii).} We again proceed by contradiction, and we assume that there exist two-element subsets $A$ and $B$ 
 of $V(C)$ such that no minimum transversal of $C$ has a nonempty intersection with each of $A$ and $B$. We then find that $A \cap B = 
 \varnothing$, since otherwise (i)
 would provide a minimum transversal of $C$ containing a vertex of $A \cap B$
 and therefore meeting both $A$ and $B$, contrary to our assumption. 
 Now, let $x$ and $y$ be distinct vertices not in $V(C)$, and define the hypergraph $C'$ by 
 $V(C') = V(C) \cup \{ x, y \}$ and 
\begin{equation}\label{displayECp} 
 E(C') = E(C) \cup \{ A \cup \{ x, y \}, B \cup \{ x, y \} \}. 
\end{equation} 
 We can then check that $C'$ is connected and 4-uniform and satisfies 
\begin{equation}\label{sCprelatesC}
 s(C') = s(C) + 4 < M. 
\end{equation} 
 More explicitly, the equality in \eqref{sCprelatesC}
 is due to how $C'$ is obtained from $C$ by adding two vertices 
 and two hyperedges, 
 with $n(C') = n(C) + 2$ and $m(C') = m(C) + 2$, 
 and the strict inequality in \eqref{sCprelatesC}
 follows directly from \eqref{sCplus9}. 

 Now, recall that the standing assumption on $M$ is such that $\sigma(K) \geq 0$ for each connected 4-uniform hypergraph $K$ such 
 that $s(K) < M$. 
 As above, we have that $C'$ is connected and 4-uniform, 
 and, from \eqref{sCprelatesC}, we see that $s(C') < M$. 
 So, from the standing assumption on $M$, 
 by letting $K = C'$ (again with $C'$ satisfying all of the required conditions in the standing assumption), 
 we are permitted to deduce that 
\begin{equation}\label{sigmaCpgeq0} 
 \sigma(C') \geq 0. 
\end{equation} 
 
 As indicated in \eqref{displayECp}, the vertex $x$ in $V(C')$ 
 is in both of the hyperedges added to $E(C)$. 
 So, adjoining $x$ to a minimum transversal of $C$ necessarily gives 
 a transversal of $C'$, 
 and hence the relation 
\begin{equation}\label{tauCprimeleq}
 \tau(C') \leq \tau(C) + 1. 
\end{equation}
 Conversely, a transversal of $C'$ of size at most $\tau(C)$ would have to consist of $\tau(C)$ vertices 
 of $V(C)$ in order to meet every hyperedge of $C$, and would therefore be a minimum transversal of $C$
 meeting both $A$ and $B$, contrary to our assumption. 
 So, this contradiction establishes that $\tau(C') > \tau(C)$, 
 and, since transversal numbers are integers, 
 we find that $\tau(C') \geq \tau(C) + 1$, 
 which, when combined with the reverse inequality on display in 
 \eqref{tauCprimeleq} gives us the equality 
 \begin{equation}\label{tauCprimeeq}
 \tau(C') = \tau(C) + 1. 
\end{equation}

 A combined application of Definition \ref{defectenvironment}, 
 the equality in \eqref{sCprelatesC}, and the equality in \eqref{tauCprimeeq}
 then gives us that 
\begin{align}
\begin{split}
 \sigma(C')
 & = 3 s(C') + 1 - 14 \tau(C') \\ 
 & = 3 \big( s(C) + 4 \big) + 1 - 14\big( \tau(C) + 1 \big).
\end{split}\label{splitsigmaCp}
\end{align}
 A combined application of Definition \ref{defectenvironment}, 
 the hypothesis in \eqref{sigmaCvanish}, and the relations shown in \eqref{splitsigmaCp}
 gives us that 
\begin{align*}
 \sigma(C')
 & = \sigma(C) - 2 \\ 
 & = - 2, 
\end{align*}
 which, in turn, contradicts the relation on display in 
 \eqref{sigmaCpgeq0}. So, our assumption that no minimum transversal of $C$ meets both $A$ and $B$ is false, 
 proving (ii). 
 
 \ 

\noindent \emph{Proof of (iii).} We again proceed by contradiction. In this case, we assume that there exists a vertex $u$ in $V(C)$ and a 
 three-element set 
\begin{equation}\label{ScontainedinV}
 S \subseteq V(C)
\end{equation} 
 such that no minimum transversal of $C$ contains $u$  and has a nonempty intersection with $S$.   We have that $u \not\in S$, since 
 otherwise (i) would provide a minimum transversal of $C$ containing
 $u$ and having a nonempty intersection with $S$, contrary to our assumption. 

 Now, let $x$, $y$, $z$, $p$, and $q$ be five pairwise distinct vertices outside of $V(C)$, and let $C''$ denote the hypergraph obtained 
 from $C$ by adjoining these vertices and the four 
 hyperedges among
\begin{equation}\label{fourhyper} 
 \{ u, x, y, z \}, S \cup \{ x \}, \{ y, z, p, q \}, \ \text{and} \ \{ u, x, p, q \}. 
\end{equation} 
 Since $\{ x, p \}$ has a nonempty intersection with each of the four added hyperedges, adjoining
 $x$ and $p$ to a minimum transversal of $C$ gives a transversal of $C''$, and hence
\begin{equation}\label{wantreverse} 
 \tau(C'') \leq \tau(C) + 2. 
\end{equation}

 Our goal, at this point, is to establish the reverse inequality corresponding to \eqref{wantreverse}. 
 So, by way of contradiction, suppose that 
\begin{equation}\label{tauassume} 
 \tau(C'') < \tau(C) + 2. 
\end{equation}
 Now, let $T$ be a minimum transversal of $C''$. Since transversal numbers are integers, 
 the assumption in \eqref{tauassume} gives us that 
\begin{align}
\begin{split}
 |T| & = \tau(C'') \\ 
 & \leq \tau(C) + 1.
\end{split}\label{orderTleq}
\end{align}
 Since each hyperedge of $C$ is also a hyperedge of $C''$, 
 the set $T \cap V(C)$ is a transversal of $C$, and hence the relation
\begin{equation}\label{intersectgeq} 
 |T \cap V(C)| \geq \tau(C). 
\end{equation}
 Since $T$ (as a transversal of $C''$) has a nonempty intersection with the hyperedge $\{ y, z, p, q \}$, 
 which is disjoint from $V(C)$, we deduce that 
\begin{equation}\label{setdiffgeq1} 
 \big| T \setminus V(C) \big| \geq 1. 
\end{equation}
 From \eqref{orderTleq}, we find that 
\begin{align}
\begin{split}
 |T| & = |T \cap V(C)| + |T \setminus V(C)| \\ 
 & \leq \tau(C) + 1. 
\end{split}\label{splitorderT}
\end{align}
 On the other hand, a combined application of \eqref{intersectgeq} and 
 \eqref{setdiffgeq1} produces the relation 
\begin{equation}\label{lowerorderT} 
 \tau(C) + 1 \leq |T \cap V(C)| + |T \setminus V(C)|. 
\end{equation} 
 From \eqref{splitorderT} and \eqref{lowerorderT}, we deduce that 
 $ |T| = \tau(C) + 1$.
 So, since 
\begin{equation}\label{rewriteorderT} 
 |T \cap V(C)| + |T \setminus V(C)| = \tau(C) + 1, 
\end{equation} 
 a combined application of \eqref{intersectgeq}, \eqref{setdiffgeq1}, and \eqref{rewriteorderT} allows us to deduce that 
\begin{equation}\label{deduceTcapVC} 
 |T \cap V(C)| = \tau(C). 
\end{equation}
 In turn, from \eqref{deduceTcapVC}, we deduce that $T \cap V(C)$ is a minimum transversal of $C$. Also observe (from 
 \eqref{rewriteorderT} and \eqref{deduceTcapVC}) that 
\begin{equation}\label{ordersetminus1} 
 |T \setminus V(C)| = |T| - |T \cap V(C)| = 1. 
\end{equation}

 Now, from our construction of $C''$, each of the vertices among $y$, $z$, $p$, and $q$ lies outside of $V(C)$. Also, recall that $T$ was 
 chosen to be a transversal of $C''$. 
 So, we have that $T$ has a nonempty intersection with the hyperedge $\{ y, z, p, q \}$, 
 which, as established, is disjoint from $V(C)$. 
 From this and from \eqref{ordersetminus1}, 
 we deduce that there exists an element 
\begin{equation}\label{winyzpq} 
 w \in \{ y, z, p, q \}
\end{equation}
 such that 
\begin{equation}\label{TminusVCw}
 T \setminus V(C) = \{ w \}. 
\end{equation} 

 Now, since $x \not\in V(C)$, and since $x \neq w$ (from \eqref{winyzpq}), 
 the equality in 
 \eqref{TminusVCw} implies that 
\begin{equation}\label{xnotinT} 
 x \not\in T. 
\end{equation} 

 Now, recalling our construction of $C''$ using the hyperedges shown in \eqref{fourhyper}, and recalling that $T$ is a minimum transversal 
 of $C''$, we find that $T$ has a nonempty intersection with the 
 hyperedge $S \cup \{ x \}$ of $C''$.
 Since $x \not\in T$, we deduce that 
\begin{equation}\label{TcapSempty} 
 T \cap S \neq \varnothing.
\end{equation}
 Now, recall that we have previously demonstrated that 
 $T \cap V(C)$ is a minimum transversal of $C$. 
 Since $S \subseteq V(C)$, we thus find, from \eqref{TcapSempty}, 
 that the minimum transversal $T \cap V(C)$ of $C$ has a nonempty intersection with $S$. 

 Recall that $T$ is a transversal of $C''$, and recall that the hyperedge $\{ u$, $ x$, $ p$, 
 $ q \}$ shown in \eqref{fourhyper} is a hyperedge of $C''$. 
 We thus obtain the relation 
\begin{equation}\label{Tcapnonempty}
 T \cap \{ u, x, p, q \} \neq \varnothing. 
\end{equation}
 Now, recall the equality
 in \eqref{TminusVCw}. This leads us to the case analysis below. 

 \ 

\noindent {\bf Case 1:} First suppose that $w \in \{ y, z \}$. Recall that the vertices among $x$, $y$, $z$, $p$, and $q$ are pairwise 
 distinct and are outside of $V(C)$ (by construction). Since each of $x$, $p$, and $q$ lies outside of $V(C)$, 
 since no vertex among $x$, $p$, and $q$ equals $w$, 
 and since (from \eqref{TminusVCw})
 the relation $T \setminus V(C) = \{ w \}$ holds, 
 we deduce that no vertex among $x$, $p$, and $q$ belongs to $T$. 
 Consequently, 
 the inclusion
\begin{equation}\label{Tcapinclude} 
 T \cap \{ u, x, p, q \} \subseteq \{ u \} 
\end{equation}
 holds. A combined application of 
 \eqref{Tcapnonempty} and \eqref{Tcapinclude} then gives us that 
 $$ T \cap \{ u, x, p, q \} = \{ u \}. $$

 \ 

\noindent {\bf Case 2:} Now, suppose that $w \in \{ p, q \}$. 
 Since the vertices among $x$, $y$, and $z$ are outside of $V(C)$
 and since none of these vertices equal $w$, 
 this and the equation indicated in \eqref{TminusVCw}
 allow us to deduce that 
\begin{equation}\label{Tcapxyz} 
 T \cap \{ x, y, z \} = \varnothing.
\end{equation}
 Moreover, again since $T$ is a transversal of $C''$ 
 and since the hyperedge $\{ u, x, y, z \}$
 shown in \eqref{fourhyper} is a hyperedge of $C''$, 
 we deduce that 
\begin{equation}\label{Tcapuxyz} 
 T \cap \{ u, x, y, z \} \neq \varnothing. 
\end{equation}
 A combined application of \eqref{Tcapxyz} and \eqref{Tcapuxyz} then gives us that 
 $$ T \cap \{ u, x, y, z \} = \{ u \}. $$

 \ 

\noindent In either case, we have that 
\begin{equation}\label{uinTcapVC}
 u \in T \cap V(C). 
\end{equation} 
 Again, we have previously shown that $T \cap V(C)$ is a minimum transversal of $C$. 
 
 Since $T$ is a transversal of $C''$, it necessarily has a nonempty intersection with the hyperedge $S \cup \{ x \}$ shown in 
 \eqref{fourhyper}. Recalling \eqref{xnotinT}, since $x \not\in T$, 
 the nonempty intersection $T \cap \big( S \cup \{ x \} \big) \neq \varnothing$
 necessarily occurs within $S$, and we thus conclude that 
\begin{equation}\label{TcapSnotnull}
 T \cap S \neq \varnothing. 
\end{equation}
 From the inclusion on display in \eqref{ScontainedinV}, 
 this and \eqref{TcapSnotnull} together give us that 
\begin{align}
\begin{split}
 \big( T \cap V(C) \big) \cap S 
 & = T \cap S \\ 
 & \neq \varnothing.
\end{split}\label{TcapVCcapS}
\end{align}

 Recall that we have established that $| T \cap V(C) | = \tau(C)$ and that $| T \setminus V(C) | = 1$. Moreover, we have established, as 
 above, a minimum transversal $T \cap V(C)$ of $C$ containing $u$ 
 (recalling \eqref{uinTcapVC}) and having a nonempty 
 intersection with $S$ (recalling \eqref{TcapVCcapS}). 

 Now, recall that we assumed that 
 no minimum transversal of $C$ contains $u$ 
 and has a nonempty intersection with $S$. 
 Since $T \cap V(C)$ is a minimum transversal of $C$ containing $u$, 
 our initial assumption would require that 
 $\big( T \cap V(C) \big) \cap S = \varnothing$, contradicting \eqref{TcapVCcapS}. 
 This contradiction establishes that 
 $ \tau(C'') \geq \tau(C) + 2$, 
 which, together with the reverse inequality shown in \eqref{wantreverse}, 
 establishes that 
\begin{equation}\label{tauCppequals} 
 \tau(C'') = \tau(C) + 2. 
\end{equation} 

 By construction, the hypergraph $C''$ is simple and 4-uniform, with 
\begin{equation}\label{nCppmCpp} 
 n(C'') = n(C) + 5 \ \text{and} \ m(C'') = m(C) + 4. 
\end{equation} 
 Also, we have that $C''$ is connected, since $C$ is connected and since each of the five newly added vertices belongs
 to one of the hyperedges among $\{ u, x, y, z \}$ and $\{ u, x, p, q \}$, 
 both of which contain $u \in V(C)$. 
 A combined application of \eqref{nHmHsH}, 
 \eqref{sCplus9}, and \eqref{nCppmCpp} then gives us that 
\begin{align*}
 s(C'') 
 & = n(C'') + m(C'') \\ 
 & = \big( n(C) + 5 \big) + \big( m(C) + 4 \big) \\ 
 & = s(C) + 9 \\
 & < M.
\end{align*}
 Since $C''$ is a connected 4-uniform hypergraph satisfying $s(C'') < M$, 
 the standing assumption on $M$, applied with $K = C''$, gives 
\begin{equation}\label{nonnegativesigma} 
 \sigma(C'') \geq 0. 
\end{equation} 
 Using the relation 
 $s(C'') = s(C) + 9$ along with \eqref{tauCppequals} and the assumed vanishing relation in 
 \eqref{sigmaCvanish} and along with Definition \ref{defectenvironment}, we find that 
\begin{align*}
 \sigma(C'')
 & = 3 s(C'') + 1 - 14 \tau(C'') \\ 
 & = 3 \big( s(C) + 9 \big) + 1 - 14 \big( \tau(C) + 2 \big) \\ 
 & = \sigma(C) - 1 \\ 
 & = -1,
\end{align*}
 thus contradicting \eqref{nonnegativesigma} and completing our proof of (iii). \qed

\begin{lemma}\label{lem:four-constraints}
 Let $V_1$, $V_2$, and $V_3$ be disjoint finite sets, and let $\mathcal{T}_i$ denote a nonempty family of subsets of $V_i$. Suppose that 
 every family has the three properties
in Lemma~\ref{lemmaroman}, with its own ground set in place of $V(C)$.
Let $P_1,P_2,P_3,P_4$ be three-element subsets of $V_1\cup V_2\cup V_3$.
In the bipartite graph joining $i\in\{1,2,3\}$ to $j\in\{1,2,3,4\}$
when $V_i\cap P_j\ne\varnothing$, suppose every nonempty set $U$ of left
indices satisfies 
\begin{equation}\label{NUhypothesis}
 |N(U)|\geq|U|+1. 
\end{equation}
 Then there are $T_i \in\mathcal{T}_i$ such that
$T_1\cup T_2\cup T_3$ meets all four sets $P_j$.
\end{lemma}

\begin{proof}
 Throughout this proof, properties \textup{(i)}--\textup{(iii)} refer to the corresponding properties in Lemma~\ref{lemmaroman}, which 
 each family $\mathcal{T}_i$ is assumed to satisfy on its ground set $V_i$.

Suppose, for a contradiction, that there are no choices
$T_i\in\mathcal{T}_i$, for $i\in\{1,2,3\}$, such that
$T_1\cup T_2\cup T_3$ meets all four sets $P_j$.
For $j\in\{1,2,3,4\}$ and $i\in\{1,2,3\}$, write
\[
A_{ji}=P_j\cap V_i,
\qquad
a_{ji}=|A_{ji}|.
\]
Since the ground sets are pairwise disjoint and each $P_j$
is a three-element subset of their union, we have
\begin{equation}\label{eq:four-constraints-row-sums}
a_{j1}+a_{j2}+a_{j3}=3
\qquad
(j\in\{1,2,3,4\}).
\end{equation}
 Moreover, the hypothesis indicated in \eqref{NUhypothesis}, applied to each
singleton set of left indices, gives
\begin{equation}\label{eq:four-constraints-positive-degrees}
|N(\{i\})|\geq 2
\qquad
(i\in\{1,2,3\}).
\end{equation}

\medskip
\noindent
\emph{Step 1: Every $P_j$ meets at least two ground sets.}

Suppose that $P_j\subseteq V_i$ for some indices $j$ and $i$.
For every nonempty $U\subseteq\{1,2,3\}$, we have
\begin{align*}
\left|
\bigcup_{h\in U}
\bigl(N(\{h\})\setminus\{j\}\bigr)
\right|
&=|N(U)\setminus\{j\}|\\
&\geq |N(U)|-1\\
&\geq |U|.
\end{align*}
The corresponding Hall condition also holds for
$U=\varnothing$, since both sides are then zero.
Consequently, Hall's marriage theorem, in the formulation
given in Section~\ref{secprelim}, provides a bijection
\[
\varphi:\{1,2,3\}\longrightarrow
\{1,2,3,4\}\setminus\{j\}
\]
such that
\[
P_{\varphi(h)}\cap V_h\neq\varnothing
\qquad
(h\in\{1,2,3\}).
\]
Indeed, Hall's theorem first provides three distinct right
indices; since there are exactly three available right
indices, all of them are used.

Choose a vertex
\[
u\in P_{\varphi(i)}\cap V_i.
\]
By property \textup{(iii)}, applied to $u$ and the
three-element subset $P_j$ of $V_i$, there is a member
$T_i\in\mathcal{T}_i$ such that
\[
u\in T_i
\qquad\text{and}\qquad
T_i\cap P_j\neq\varnothing.
\]
Thus $T_i$ has a nonempty intersection with both $P_{\varphi(i)}$ and $P_j$.
For each $h\in\{1,2,3\}\setminus\{i\}$, choose a vertex
\[
v_h\in P_{\varphi(h)}\cap V_h.
\]
Property \textup{(i)} supplies a member
$T_h\in\mathcal{T}_h$ containing $v_h$.
The resulting union $T_1\cup T_2\cup T_3$ meets $P_j$
and all three sets indexed by the image of $\varphi$.
It therefore has a nontrivial intersection with all four sets $P_j$, contrary to our
assumption.

It follows that every $P_j$ meets at least two ground sets.
Since $|P_j|=3$, this also gives
\begin{equation}\label{eq:four-constraints-intersection-size}
0\leq a_{ji}\leq 2
\qquad
(j\in\{1,2,3,4\},\ i\in\{1,2,3\}).
\end{equation}

\medskip
\noindent
\emph{Step 2: A local bound for admissible pairs.}

Fix $i\in\{1,2,3\}$.
We call a pair $\{j,k\}$ of distinct right indices
\emph{admissible at $i$} if $A_{ji}$ and $A_{ki}$ are
nonempty and there is a bijection
\[
f:\{1,2,3,4\}\setminus\{j,k\}
\longrightarrow
\{1,2,3\}\setminus\{i\}
\]
such that
\[
P_\ell\cap V_{f(\ell)}\neq\varnothing
\qquad
\bigl(\ell\in\{1,2,3,4\}\setminus\{j,k\}\bigr).
\]
Thus admissibility means that the other two sets can be
assigned to the other two ground sets, one to each, with
both assigned intersections nonempty.

Suppose that $\{j,k\}$ is admissible at $i$.
No member of $\mathcal{T}_i$ can meet both $A_{ji}$ and
$A_{ki}$.
Indeed, if such a member $T_i$ existed, choose, for each
$\ell\in\{1,2,3,4\}\setminus\{j,k\}$, a vertex
\[
v_\ell\in P_\ell\cap V_{f(\ell)}.
\]
By property \textup{(i)}, choose
$T_{f(\ell)}\in\mathcal{T}_{f(\ell)}$ containing $v_\ell$.
Since $f$ is a bijection onto the other two ground-set
indices, this makes exactly one choice from each of the
other two families.
Together with $T_i$, these choices meet all four sets,
a contradiction.
We have therefore proved that, whenever $\{j,k\}$ is
admissible at $i$, the implication 
\begin{equation}\label{eq:four-constraints-incompatibility}
T\cap A_{ji}\neq\varnothing
\quad\Longrightarrow\quad
T\cap A_{ki}=\varnothing
\end{equation}
 holds for $T$ in $\mathcal{T}_i$. 

 In particular, every pair $\{j,k\}$ admissible at $i$ satisfies
\begin{equation}\label{eq:four-constraints-disjointness}
A_{ji}\cap A_{ki}=\varnothing.
\end{equation}
 For otherwise, property \textup{(i)}, applied to a vertex in this intersection, would give a member of $\mathcal{T}_i$ meeting both sets, 
 contradicting \eqref{eq:four-constraints-incompatibility}.

We now claim that if
$J\subseteq\{1,2,3,4\}$ is nonempty, every $A_{ji}$ with
$j\in J$ is nonempty, and every pair of distinct indices
in $J$ is admissible at $i$, then
\begin{equation}\label{eq:four-constraints-local-bound}
\sum_{j\in J}a_{ji}\leq 3.
\end{equation}
If $|J|=1$, this follows from
\eqref{eq:four-constraints-intersection-size}.
If $|J|=2$ and the sum were at least four, both
intersections would have size two.
Property \textup{(ii)} would then give a member of
$\mathcal{T}_i$ meeting both intersections, contrary to
\eqref{eq:four-constraints-incompatibility}.

It remains to consider $|J|\geq 3$.
Suppose that
\begin{equation}\label{sumgeq4}
 \sum_{j\in J}a_{ji}\geq 4.
\end{equation}
By \eqref{eq:four-constraints-disjointness}, the sets
$A_{ji}$, for $j\in J$, are pairwise disjoint.
Choose $h\in J$ so that $a_{hi}$ is as small as possible.
Each of these intersection sizes is either one or two,
by nonemptiness and
\eqref{eq:four-constraints-intersection-size}.
If $a_{hi}=1$, then an application of \eqref{sumgeq4} would give us that 
\begin{align*}
 \sum_{j\in J\setminus\{h\}}a_{ji}
 & = 
 \sum_{j\in J}a_{ji} - 1 \\ 
 & \geq 3.
\end{align*}
 If $a_{hi}=2$, the minimality of $a_{hi}$ implies that every intersection in the collection has size two. Since there are at least two other 
 intersections, their
sizes sum to at least four.
Thus, in either case, the relations among 
\begin{align*}
 \left|
\bigcup_{j\in J\setminus\{h\}}A_{ji}
\right|
 & = 
\sum_{j\in J\setminus\{h\}}a_{ji} \\ 
 & \geq 3 
\end{align*}
 hold. 
 
 Choose a vertex $u\in A_{hi}$ and a three-element set
\[
S\subseteq
\bigcup_{j\in J\setminus\{h\}}A_{ji}.
\]
Property \textup{(iii)} gives a member
$T\in\mathcal{T}_i$ containing $u$ and meeting $S$.
Choose a vertex $w\in T\cap S$.
There is an index $k\in J\setminus\{h\}$ such that
$w\in A_{ki}$. Consequently, $T$ meets both $A_{hi}$ and $A_{ki}$, contradicting
\eqref{eq:four-constraints-incompatibility}, since
$\{h,k\}$ is admissible at $i$.
This proves \eqref{eq:four-constraints-local-bound}.

\medskip
\noindent
\emph{Step 3: Some ground set meets all four sets $P_j$.}

 Suppose that every ground set meets at most three of the sets $P_j$. Fix $i\in\{1,2,3\}$ and two distinct indices $j,k$ such that $A_{ji}$ 
 and $A_{ki}$ are nonempty. At least one of the remaining two sets, say $P_\ell$, avoids $V_i$, since $V_i$ does not meet all four sets. 
 By Step~1, $P_\ell$ meets both of the other ground sets. The other remaining set, say $P_r$, meets at least one
ground set other than $V_i$, again by Step~1.

Assign $P_r$ to a ground set other than $V_i$ that it
meets, and assign $P_\ell$ to the remaining ground set.
Both assigned intersections are nonempty.
Thus $\{j,k\}$ is admissible at $i$.

It follows that every pair of distinct indices in
\begin{equation}\label{defineJi}
 J_i=\{j\in\{1,2,3,4\}:A_{ji}\neq\varnothing\}
\end{equation}
 is admissible at $i$.
 Observe that the family on the right-hand side of \eqref{defineJi}
 is nonempty: In fact, it has at least two
elements, by
\eqref{eq:four-constraints-positive-degrees}.
Applying \eqref{eq:four-constraints-local-bound}, we obtain
\[
\sum_{j=1}^{4}a_{ji}
=
\sum_{j\in J_i}a_{ji}
\leq 3.
\]
Summing over the three ground sets and using
\eqref{eq:four-constraints-row-sums}, we obtain
\[
12
=
\sum_{j=1}^{4}\sum_{i=1}^{3}a_{ji}
=
\sum_{i=1}^{3}\sum_{j=1}^{4}a_{ji}
\leq 9,
\]
a contradiction.

After relabelling the ground sets, we may therefore
assume that $V_3$ meets all four sets. Thus
\begin{equation}\label{eq:four-constraints-common-ground-set}
a_{j3}\geq 1
\qquad
(j\in\{1,2,3,4\}).
\end{equation}

\medskip
\noindent
\emph{Step 4: The remaining configuration is impossible.}

Not every pair of distinct right indices can be
admissible at $3$.
Indeed, if every pair were admissible there, then
\eqref{eq:four-constraints-local-bound}, applied with
$J=\{1,2,3,4\}$, would give
\[
\sum_{j=1}^{4}a_{j3}\leq 3,
\]
contrary to
\eqref{eq:four-constraints-common-ground-set}.

Relabel the right indices so that $\{3,4\}$ is a pair
that is not admissible at $3$.
Since $A_{33}$ and $A_{43}$ are nonempty, the definition
of admissibility implies that $P_1$ and $P_2$ cannot be
assigned to $V_1,V_2$, one to each, through nonempty
intersections.

Each of $P_1$ and $P_2$ meets at least one of $V_1,V_2$,
because it meets $V_3$ and, by Step~1, is not contained
in $V_3$.
If either set met both $V_1$ and $V_2$, we could assign
the other set to one of these ground sets that it meets,
and assign the first set to the remaining ground set.
If each met exactly one of $V_1,V_2$, but these ground
sets were different, the assignment would also exist.
Consequently, $P_1$ and $P_2$ must meet exactly the same
one of $V_1,V_2$ and avoid the other.

Exchanging $V_1,V_2$ if necessary, we may assume that
\begin{equation}\label{eq:four-constraints-first-pair}
a_{11}=a_{21}=0,
\qquad
a_{12},a_{13},a_{22},a_{23}\geq 1.
\end{equation}
Thus $P_1$ and $P_2$ each meet exactly $V_2$ and $V_3$.
By \eqref{eq:four-constraints-positive-degrees}, $V_1$
must meet at least two of the sets $P_j$.
Since it meets neither $P_1$ nor $P_2$, it meets both
$P_3$ and $P_4$. Hence
\begin{equation}\label{eq:four-constraints-second-pair}
a_{31}\geq 1,
\qquad
a_{41}\geq 1.
\end{equation}

The pair $\{1,2\}$ is admissible at $2$: assign $P_3$
to $V_1$ and $P_4$ to $V_3$, using
\eqref{eq:four-constraints-second-pair} and
\eqref{eq:four-constraints-common-ground-set}.
Therefore, by
\eqref{eq:four-constraints-local-bound},
\[
a_{12}+a_{22}\leq 3.
\]
Since $a_{11}=a_{21}=0$, the row sums in
\eqref{eq:four-constraints-row-sums} now give
\[
a_{13}+a_{23}
=
6-(a_{12}+a_{22})
\geq 3.
\]
Both $a_{13}$ and $a_{23}$ are positive and at most two.
Thus at least one of them equals two.
Exchanging $P_1,P_2$ if necessary, we may assume that
\begin{equation}\label{eq:four-constraints-double-intersection}
a_{13}=2.
\end{equation}

We next observe that every pair $\{r,s\}$ with
\[
r\in\{1,2\},
\qquad
s\in\{3,4\}
\]
is admissible at $3$.
Indeed, assign the remaining set from $\{P_1,P_2\}$
to $V_2$ and the remaining set from $\{P_3,P_4\}$
to $V_1$.
The assigned intersections are nonempty by
\eqref{eq:four-constraints-first-pair} and
\eqref{eq:four-constraints-second-pair}, respectively.

We claim that $A_{33}\cup A_{43}$ has exactly one element.
If this union had at least two elements, we could choose
a two-element subset
\[
B\subseteq A_{33}\cup A_{43}.
\]
By \eqref{eq:four-constraints-double-intersection},
$A_{13}$ is also a two-element subset of $V_3$.
Property \textup{(ii)}, applied to $A_{13}$ and $B$,
would therefore give a member $T\in\mathcal{T}_3$
such that
\[
T\cap A_{13}\neq\varnothing
\qquad\text{and}\qquad
T\cap B\neq\varnothing.
\]
A vertex in $T\cap B$ belongs to at least one of
$A_{33},A_{43}$.
Thus $T$ would meet $A_{13}$ and at least one of
$A_{33},A_{43}$.
This contradicts
\eqref{eq:four-constraints-incompatibility}, since both
$\{1,3\}$ and $\{1,4\}$ are admissible at $3$.

 It follows that $|A_{33}\cup A_{43}|\leq 1$. Both sets are nonempty by
\eqref{eq:four-constraints-common-ground-set}, so there
is a vertex $v\in V_3$ such that
\begin{equation}\label{eq:four-constraints-common-singleton}
A_{33}=A_{43}=\{v\}.
\end{equation}

Now the pair $\{3,4\}$ is admissible at $1$:
assign $P_1$ to $V_2$ and $P_2$ to $V_3$, using
\eqref{eq:four-constraints-first-pair}.
Applying \eqref{eq:four-constraints-local-bound} gives
\[
a_{31}+a_{41}\leq 3.
\]
Both terms are positive integers by
\eqref{eq:four-constraints-second-pair}, so at least
one equals one.
Exchanging $P_3,P_4$ if necessary, we may assume that
$a_{31}=1$.
Equation~\eqref{eq:four-constraints-common-singleton}
gives $a_{33}=1$, and then
\eqref{eq:four-constraints-row-sums}, with $j=3$,
gives $a_{32}=1$.
Thus
\begin{equation}\label{eq:four-constraints-full-triple}
a_{31}=a_{32}=a_{33}=1.
\end{equation}

 The pair $\{1,2\}$ is now admissible at $3$. Indeed, assign $P_3$ to $V_2$, using \eqref{eq:four-constraints-full-triple}, and assign
$P_4$ to $V_1$, using
\eqref{eq:four-constraints-second-pair}.
We have already established that $\{1,3\}$ and
$\{2,3\}$ are admissible at $3$.
Consequently, every pair of distinct indices in
$\{1,2,3\}$ is admissible at $3$.
The corresponding intersections are nonempty, so
\eqref{eq:four-constraints-local-bound} gives
\[
a_{13}+a_{23}+a_{33}\leq 3.
\]
On the other hand,
\eqref{eq:four-constraints-double-intersection},
\eqref{eq:four-constraints-first-pair}, and
\eqref{eq:four-constraints-full-triple} give
\[
a_{13}+a_{23}+a_{33}
\geq 2+1+1=4.
\]
This is a contradiction.

 Our initial contrary assumption is therefore false. Hence there are members $T_i\in\mathcal{T}_i$, for $i\in\{1, 2, 
 3\}$, such that $T_1\cup T_2\cup T_3$ meets all four sets $P_j$.
\end{proof}

 We are now in a position to prove our main result, as below. 

\begin{theorem}\label{thm:main}
Every finite connected 4-uniform hypergraph $H$ satisfies
\begin{equation}\label{eq:main}
14\tau(H)\leq3 s(H)+1.
\end{equation}
For every integer $k\geq0$ there is a connected 4-uniform hypergraph with
\[
n=18k+6,\qquad m=10k+3,\qquad \tau=6k+2
\]
 attaining equality in \eqref{eq:main}. In particular, $q(4) = \frac{3}{14}$. 
\end{theorem}

\begin{proof}
 Recall the definition
\[
s(H)=n(H)+m(H)
\]
in \eqref{nHmHsH}, and the definition of the defect
\[
\sigma(H)=3s(H)+1-14\tau(H)
\]
in \eqref{definesigma}.
Thus the inequality in \eqref{eq:main} is equivalent
to the assertion that $\sigma(H)\geq 0$.

Suppose, for a contradiction, that this assertion is
false, and choose a finite connected $4$-uniform
hypergraph $H$ with $\sigma(H)<0$ for which $s(H)$
is as small as possible.
Write
\begin{equation}\label{eq:main-counterexample}
M=s(H),
\qquad
\sigma(H)=3M+1-14\tau(H)<0.
\end{equation}
By the minimality of $M$, we have
\begin{equation}\label{eq:main-minimality}
\sigma(K)\geq 0
\end{equation}
for every finite connected $4$-uniform hypergraph $K$
satisfying $s(K)<M$.
In particular, this choice of $M$ satisfies the standing
hypothesis preceding Lemmas~\ref{Mlemma} and
\ref{lemmaroman}.

If $H$ had no hyperedges, then $\tau(H)=0$, and
\eqref{definesigma} would give
\[
\sigma(H)=3n(H)+1>0,
\]
contrary to \eqref{eq:main-counterexample}.
Hence $H$ has a hyperedge, so $n(H)\geq 4$.
Since $H$ is connected, it has no isolated vertices.

\medskip
\noindent
\emph{Step 1: The hypergraph $H$ is $\tau$-critical.}

Suppose that there is a hyperedge $e\in E(H)$ such that
\[
\tau(H-e)=\tau(H).
\]
Here $H-e$ is obtained by deleting the hyperedge $e$
while retaining every vertex.
Let $D_1,\ldots,D_r$ denote all the connected components
of $H-e$, including any isolated vertices.

Every component $D_j$ contains a vertex of $e$.
Indeed, if $V(D_j)\cap e=\varnothing$, then restoring
$e$ would not connect $D_j$ to any other component.
Since $e$ has vertices outside $D_j$, this would
contradict the connectedness of $H$.
The components are vertex-disjoint and $|e|=4$, so
\[
r\leq 4.
\]
Moreover, \eqref{nHmHsH} gives
\[
\sum_{j=1}^{r}s(D_j)=M-1.
\]
Thus each $D_j$ satisfies $s(D_j)<M$.
Each is connected and $4$-uniform, with an isolated
vertex being regarded as a connected hypergraph with
no hyperedges.
Consequently, \eqref{eq:main-minimality} applies to
every $D_j$.

Transversal numbers add over connected components,
since every hyperedge is contained in one component.
Using \eqref{definesigma} and
\eqref{eq:main-minimality}, we therefore obtain
\begin{align*}
14\tau(H)
&=14\tau(H-e)\\
&=\sum_{j=1}^{r}14\tau(D_j)\\
&\leq \sum_{j=1}^{r}\bigl(3s(D_j)+1\bigr)\\
&=3(M-1)+r\\
&\leq 3M+1.
\end{align*}
This contradicts \eqref{eq:main-counterexample}.
Hence $H$ is $\tau$-critical.

Deleting a hyperedge decreases the transversal number
by at most one: adjoining any vertex of the deleted
hyperedge to a minimum transversal of the remaining
hypergraph gives a transversal of the original
hypergraph.
It follows that
\begin{equation}\label{eq:main-edge-deletion}
\tau(H-e)=\tau(H)-1
\qquad
(e\in E(H)).
\end{equation}
Furthermore, every minimum transversal $Q$ of $H-e$
satisfies
\begin{equation}\label{eq:main-avoiding-deleted-edge}
Q\cap e=\varnothing.
\end{equation}
Otherwise, $Q$ would meet every hyperedge of $H$ and
would have cardinality $\tau(H)-1$, contradicting the
definition of $\tau(H)$.

\medskip
\noindent
\emph{Step 2: Delete a vertex of degree at least four.}

If $\Delta(H)\leq 3$, then
Lemma~\ref{fromestablished}, applied to the connected,
$4$-uniform, $\tau$-critical hypergraph $H$, would give
$\sigma(H)\geq 0$.
Thus there is a vertex $v\in V(H)$ such that
\begin{equation}\label{eq:main-high-degree}
d=\deg_H(v)\geq 4.
\end{equation}
Enumerate the hyperedges containing $v$ as
$e_1,\ldots,e_d$.

Let $H'$ be the hypergraph obtained by deleting $v$
and all $d$ hyperedges containing it, while retaining
every other vertex. Thus
\[
V(H')=V(H)\setminus\{v\},
\qquad
E(H')=E(H)\setminus\{e_1,\ldots,e_d\}.
\]
Let $C_1,\ldots,C_c$ denote all the connected components
of $H'$, including any isolated vertices, and put
\[
V_j=V(C_j)
\qquad
(j\in\{1,\ldots,c\}).
\]
Since $n(H)\geq 4$, the hypergraph $H'$ has at least
three vertices, and therefore $c\geq 1$.
The sets $V_1,\ldots,V_c$ partition
$V(H)\setminus\{v\}$.

Exactly one vertex and $d$ hyperedges have been deleted.
Consequently, \eqref{nHmHsH} gives
\begin{equation}\label{eq:main-residual-size}
\sum_{j=1}^{c}s(C_j)=M-1-d.
\end{equation}
In particular, each $C_j$ satisfies $s(C_j)<M$, so
\begin{equation}\label{eq:main-component-nonnegative}
\sigma(C_j)\geq 0
\qquad
(j\in\{1,\ldots,c\}),
\end{equation}
by \eqref{eq:main-minimality}.

We next establish
\begin{equation}\label{eq:main-residual-transversal}
\tau(H')
=
\sum_{j=1}^{c}\tau(C_j)
=
\tau(H)-1.
\end{equation}
The first equality follows from additivity over
components.
For the second, adjoining $v$ to any transversal of
$H'$ gives a transversal of $H$: the original
transversal meets every hyperedge not containing $v$,
and $v$ meets every remaining hyperedge.
Hence
\[
\tau(H)\leq \tau(H')+1.
\]
Conversely, let $Q$ be a minimum transversal of $H-e_1$.
By \eqref{eq:main-edge-deletion} and
\eqref{eq:main-avoiding-deleted-edge},
\[
|Q|=\tau(H)-1
\qquad\text{and}\qquad
Q\cap e_1=\varnothing.
\]
Since $v\in e_1$, we have $v\notin Q$.
Every hyperedge of $H'$ is a hyperedge of $H-e_1$,
so $Q$ is a transversal of $H'$.
Thus
\[
\tau(H')\leq |Q|=\tau(H)-1.
\]
The two inequalities prove
\eqref{eq:main-residual-transversal}.

\medskip
\noindent
\emph{Step 3: The resulting family of constraints is critical.}

For each $j\in\{1,\ldots,c\}$, let $\mathcal{T}_j$
denote the family of minimum transversals of $C_j$.
Each family is nonempty.
If $C_j$ is an isolated vertex, then
$\mathcal{T}_j=\{\varnothing\}$, which is also a
nonempty family.

 For $\ell\in\{1,\ldots,d\}$, define $ P_\ell=e_\ell\setminus\{v\}$. 
Because $H$ is $4$-uniform and every vertex other
than $v$ has been retained, each $P_\ell$ is a
three-element subset of
\[
\bigcup_{j=1}^{c}V_j=V(H)\setminus\{v\}.
\]

We claim that the family of constraints
$P_1,\ldots,P_d$ is critical relative to
$\mathcal{T}_1,\ldots,\mathcal{T}_c$, in the sense of
Definition~\ref{definecritical}.

First, suppose that there were choices
$T_j\in\mathcal{T}_j$, for $j\in\{1,\ldots,c\}$,
such that
\[
T=\bigcup_{j=1}^{c}T_j
\]
met every $P_\ell$.
The set $T$ meets every hyperedge of $H'$ because
each $T_j$ is a transversal of $C_j$.
It also meets every hyperedge $e_\ell$ containing
$v$, because $P_\ell\subseteq e_\ell$.
Thus $T$ would be a transversal of $H$.
The ground sets $V_j$ are pairwise disjoint, so
\eqref{eq:main-residual-transversal} would give
\[
|T|
=
\sum_{j=1}^{c}|T_j|
=
\sum_{j=1}^{c}\tau(C_j)
=
\tau(H)-1,
\]
a contradiction.
This establishes condition \textup{(i)} of
Definition~\ref{definecritical}.

For condition \textup{(ii)}, fix
$\ell\in\{1,\ldots,d\}$, and let $Q_\ell$ be a minimum
transversal of $H-e_\ell$.
By \eqref{eq:main-edge-deletion} and
\eqref{eq:main-avoiding-deleted-edge},
\[
|Q_\ell|=\tau(H)-1,
\qquad
Q_\ell\cap e_\ell=\varnothing,
\qquad
v\notin Q_\ell.
\]
For every $j$, the restriction $Q_\ell\cap V_j$ is a
transversal of $C_j$, since every hyperedge of $C_j$
is a hyperedge of $H-e_\ell$.
Hence
\[
|Q_\ell\cap V_j|\geq \tau(C_j).
\]
Since the sets $V_j$ partition $V(H)\setminus\{v\}$
and $v\notin Q_\ell$, we have
\begin{align*}
\sum_{j=1}^{c}\tau(C_j)
&\leq \sum_{j=1}^{c}|Q_\ell\cap V_j|\\
&=|Q_\ell|\\
&=\tau(H)-1\\
&=\sum_{j=1}^{c}\tau(C_j).
\end{align*}
Equality therefore holds in every individual
inequality
$|Q_\ell\cap V_j|\geq\tau(C_j)$.
It follows that
\begin{equation}\label{eq:main-critical-witnesses}
T_j^{(\ell)}=Q_\ell\cap V_j
\in\mathcal{T}_j
\qquad
(j\in\{1,\ldots,c\}).
\end{equation}

For every $r\in\{1,\ldots,d\}\setminus\{\ell\}$,
the set $Q_\ell$ meets $e_r$, because $e_r$ is a
hyperedge of $H-e_\ell$.
Since $v\notin Q_\ell$, this gives
\[
Q_\ell\cap P_r
=
Q_\ell\cap\bigl(e_r\setminus\{v\}\bigr)
\neq\varnothing.
\]
Moreover,
\[
\bigcup_{j=1}^{c}T_j^{(\ell)}=Q_\ell.
\]
Thus the choices in
\eqref{eq:main-critical-witnesses} meet every constraint
other than possibly $P_\ell$.
This proves condition \textup{(ii)} of
Definition~\ref{definecritical}, and hence establishes
the claimed criticality.

\medskip
\noindent
\emph{Step 4: The defect calculation forces three components
of defect zero.}

Use Definitions~\ref{defineusable}, \ref{defineNU},
and \ref{defineactive} for the families and constraints
just constructed.
Let $a$ be the number of active indices and let
$b=c-a$ be the number of inactive indices.
By Lemma~\ref{lemmaboundNU},
\begin{equation}\label{eq:main-active-count}
a\leq d-1.
\end{equation}
 The same lemma gives the inequality in 
 \eqref{NUgeqUplus1} for every nonempty set of active
indices.

Every component $C_j$ contains a vertex of at least
one of the deleted hyperedges $e_1,\ldots,e_d$.
Indeed, otherwise every hyperedge of $H$ meeting
$V_j$ would already be a hyperedge of $H'$ and would
be contained in $V_j$.
The component $C_j$ would then remain disconnected
from $v$ in $H$, contrary to the connectedness of $H$.

Suppose that $j$ is inactive.
Choose $\ell$ and a vertex
\[
w\in V_j\cap e_\ell=V_j\cap P_\ell.
\]
 Since $j$ is inactive, we have that $N(\{j\})$ is empty. 
  According to Definition~\ref{defineNU}, the intersection
$V_j\cap P_\ell$ contains no usable vertex.
In particular, $w$ belongs to no member of
$\mathcal{T}_j$, which means that $w$ belongs to no
minimum transversal of $C_j$.

The hypergraph $C_j$ is connected and $4$-uniform,
and $s(C_j)<M$ by
\eqref{eq:main-residual-size}.
The standing hypothesis needed for Lemma~\ref{Mlemma}
holds by \eqref{eq:main-minimality}.
Thus Lemma~\ref{Mlemma} gives
\begin{equation}\label{eq:main-inactive-defects}
\sigma(C_j)\geq 4
\qquad
\text{for every inactive index }j.
\end{equation}
This argument also includes isolated components:
an isolated vertex belongs to no minimum transversal
of its component, whose unique minimum transversal
is the empty set.

We now combine \eqref{definesigma},
\eqref{eq:main-residual-size}, and
\eqref{eq:main-residual-transversal}.
These give the exact identity
\begin{align}
\sigma(H)
&=3M+1-14\tau(H)\notag\\
&=
3\left(\sum_{j=1}^{c}s(C_j)+1+d\right)
+1
-14\left(\sum_{j=1}^{c}\tau(C_j)+1\right)
\notag\\
&=
\sum_{j=1}^{c}\sigma(C_j)+3d-10-c.
\label{eq:main-defect-identity}
\end{align}
Using \eqref{eq:main-component-nonnegative},
\eqref{eq:main-inactive-defects}, and $c=a+b$,
we obtain
\begin{align}
\sigma(H)
&\geq 4b+3d-10-(a+b)\notag\\
&=3d-10-a+3b\notag\\
&\geq 2d-9+3b,
\label{eq:main-defect-estimate}
\end{align}
where the last inequality uses
\eqref{eq:main-active-count}.

If $d\geq 5$, then
\eqref{eq:main-defect-estimate} would give
$\sigma(H)\geq 1$, a contradiction.
Together with \eqref{eq:main-high-degree}, this
forces $d=4$.
The same estimate now gives
\[
\sigma(H)\geq -1+3b.
\]
Since $\sigma(H)<0$ and $b$ is a nonnegative integer,
we must have $b=0$.
Finally, $\sigma(H)$ is an integer, so
$-1\leq\sigma(H)<0$ implies $\sigma(H)=-1$.
Thus
\begin{equation}\label{eq:main-forced-values}
d=4,
\qquad
b=0,
\qquad
\sigma(H)=-1.
\end{equation}

 Since $b=0$, every component index is active and $c=a\leq 3$, by \eqref{eq:main-active-count}. Substituting 
 \eqref{eq:main-forced-values} into \eqref{eq:main-defect-identity} gives
\[
-1=\sum_{j=1}^{c}\sigma(C_j)+2-c,
\]
or equivalently,
\[
\sum_{j=1}^{c}\sigma(C_j)=c-3.
\]
Every summand is nonnegative by
\eqref{eq:main-component-nonnegative}, so $c\geq 3$.
Consequently,
\begin{equation}\label{eq:main-tight-components}
c=a=3,
\qquad
\sigma(C_1)=\sigma(C_2)=\sigma(C_3)=0.
\end{equation}

\medskip
\noindent
\emph{Step 5: Apply Lemmas~\ref{lemmaroman} and
\ref{lem:four-constraints}.}

We first check the size hypothesis required by
Lemma~\ref{lemmaroman}.
A component consisting of one isolated vertex has
$s=1$ and $\tau=0$, and hence has defect $4$ by
\eqref{definesigma}.
Thus \eqref{eq:main-tight-components} implies that
none of $C_1,C_2,C_3$ is an isolated vertex.
Each therefore has at least one hyperedge.
Since each is $4$-uniform, it has at least four
vertices and at least one hyperedge, giving
\[
s(C_j)\geq 5
\qquad
(j\in\{1,2,3\}).
\]

Equations~\eqref{eq:main-residual-size},
\eqref{eq:main-forced-values}, and
\eqref{eq:main-tight-components} give
\[
M=s(C_1)+s(C_2)+s(C_3)+5.
\]
 Hence, for every $j\in\{1,2,3\}$, the relations among 
\begin{align}
\begin{split}
M-s(C_j) & 
 = 
  5+\sum_{\substack{1\leq h\leq 3\\ h\neq j}}s(C_h) \\ 
 & \geq 5+5+5 
\end{split}\label{eq:main-flexibility-size}
\end{align}
 hold, with     $s(C_j)+9<M$.

 Thus \eqref{eq:main-tight-components} and \eqref{eq:main-flexibility-size} verify, respectively,
the hypotheses \eqref{sigmaCvanish} and
\eqref{sCplus9} of Lemma~\ref{lemmaroman} for each
$C_j$.
The required standing hypothesis on $M$ holds by
\eqref{eq:main-minimality}.
Therefore each family $\mathcal{T}_j$ has all three
properties in Lemma~\ref{lemmaroman}.

Property \textup{(i)} of that lemma says that every
vertex of $V_j$ belongs to a minimum transversal of
$C_j$.
Thus every vertex of every $V_j$ is usable, in the
sense of Definition~\ref{defineusable}.
Consequently, the set of the form $N(U)$ in
Definition~\ref{defineNU} is determined by nonempty intersections:
for every $U\subseteq\{1,2,3\}$,
\begin{equation*}
N(U)
=
\bigl\{
\ell\in\{1,2,3,4\}:
V_j\cap P_\ell\neq\varnothing
\text{ for some }j\in U
\bigr\}.
\end{equation*}
 Every component index is active by \eqref{eq:main-tight-components}.
Hence the inequality \eqref{NUgeqUplus1}, supplied
by Lemma~\ref{lemmaboundNU}, holds for every nonempty
$U\subseteq\{1,2,3\}$.

We may therefore apply
Lemma~\ref{lem:four-constraints} to the disjoint
ground sets $V_1,V_2,V_3$, the families
$\mathcal{T}_1,\mathcal{T}_2,\mathcal{T}_3$, and the
four three-element sets $P_1,P_2,P_3,P_4$.
It gives choices $T_j\in\mathcal{T}_j$ such that
\[
T=T_1\cup T_2\cup T_3
\]
meets all four sets $P_\ell$.

Each $T_j$ meets every hyperedge of $C_j$, so $T$
meets every hyperedge of $H'$.
It also meets each deleted hyperedge $e_\ell$,
because it meets
$P_\ell=e_\ell\setminus\{v\}$.
Thus $T$ is a transversal of $H$.
Since the ground sets are disjoint,
\eqref{eq:main-residual-transversal} gives
\[
|T|
=
\sum_{j=1}^{3}|T_j|
=
\sum_{j=1}^{3}\tau(C_j)
=
\tau(H)-1.
\]
This contradicts the definition of $\tau(H)$.

The assumed counterexample therefore does not exist.
This proves \eqref{eq:main} for every finite connected
$4$-uniform hypergraph.

\medskip
\noindent
\emph{Step 6: Construct the equality examples.}

We give an explicit realization of the construction
of Erd\H{o}s and Tuza
\cite[p.~1185]{ErdosTuza1995}, using the hypergraph
from Example~\ref{exforfirstfig}.

Let
\[
A=\{1,2\},
\qquad
B=\{3,4\},
\qquad
D=\{5,6\},
\]
and let $\mathcal{F}$ have vertex set $A\cup B\cup D$
and hyperedge set
\[
E(\mathcal{F})
=
\{A\cup B,\ A\cup D,\ B\cup D\}.
\]
This is a connected $4$-uniform hypergraph with six
vertices and three hyperedges.
No vertex belongs to all three hyperedges, so
$\tau(\mathcal{F})\geq 2$.
On the other hand, one vertex of $A$ together with
one vertex of $B$ meets every hyperedge.
Hence
\[
\tau(\mathcal{F})=2.
\]

Fix an integer $k\geq 0$.
Take $3k+1$ vertex-disjoint copies
\[
\mathcal{F}_0,\mathcal{F}_1,\ldots,\mathcal{F}_{3k}
\]
of $\mathcal{F}$.
In the copy $\mathcal{F}_r$, denote the corresponding
two-element sets by $A_r$, $B_r$, $D_r$, and choose
$a_r\in A_r$.
For each $j\in\{1,\ldots,k\}$, add the hyperedge
\begin{equation}\label{eq:main-connecting-edges}
g_j=\{a_0,a_{3j-2},a_{3j-1},a_{3j}\}.
\end{equation}
Let $H^{(k)}$ denote the resulting hypergraph.

Each $g_j$ has four distinct vertices, since these
vertices belong to four different copies.
The hyperedges $g_1,\ldots,g_k$ are pairwise distinct:
apart from their common vertex $a_0$, they use
vertices from disjoint groups of three copies.
Moreover, no $g_j$ is an original hyperedge, since
each original hyperedge is contained in one copy,
whereas $g_j$ meets four copies.
Thus $H^{(k)}$ is simple and $4$-uniform.

If $k\geq 1$, every copy other than $\mathcal{F}_0$
is joined to $\mathcal{F}_0$ by one of the
hyperedges in \eqref{eq:main-connecting-edges}.
Since each copy is connected, $H^{(k)}$ is connected.
For $k=0$, no hyperedges are added and
$H^{(0)}=\mathcal{F}_0$, which is also connected.

No vertices are added to the original copies, and
exactly $k$ hyperedges are added.
Therefore
\begin{equation}\label{eq:main-sharpness-counts}
\begin{aligned}
n(H^{(k)})
&=6(3k+1)=18k+6,\\
m(H^{(k)})
&=3(3k+1)+k=10k+3,\\
s(H^{(k)})
&=28k+9.
\end{aligned}
\end{equation}

Every transversal of $H^{(k)}$ must contain a
transversal of the original three hyperedges in
each copy $\mathcal{F}_r$.
Since these copies have disjoint vertex sets and
$\tau(\mathcal{F}_r)=2$, it follows that
\[
\tau(H^{(k)})\geq 2(3k+1)=6k+2.
\]
For the reverse inequality, choose a vertex
$b_r\in B_r$ for each $r\in\{0,\ldots,3k\}$ and set
\[
T^{(k)}
=
\bigcup_{r=0}^{3k}\{a_r,b_r\}.
\]
 Within each copy, the pair $\{a_r, b_r\}$ has a nonempty intersection with all three original hyperedges.
Every added hyperedge contains $a_0$, which belongs
to $T^{(k)}$.
Thus $T^{(k)}$ is a transversal of $H^{(k)}$ with
cardinality $2(3k+1)$.
We conclude that
\begin{equation}\label{eq:main-sharpness-transversal}
\tau(H^{(k)})=6k+2.
\end{equation}

Combining \eqref{eq:main-sharpness-counts} and
\eqref{eq:main-sharpness-transversal}, we obtain
 $
 14\tau(H^{(k)})
 = 
84k+28
=
3(28k+9)+1
=
3s(H^{(k)})+1$. 
 Hence equality in \eqref{eq:main} is attained for
every integer $k\geq 0$, with the asserted values
of $n$, $m$, and $\tau$.

\medskip
\noindent
\emph{Step 7: Determine $q(4)$.}

Dividing \eqref{eq:main} by $14$ gives
\[
\tau(H)\leq \frac{3}{14}s(H)+\frac{1}{14}
\]
for every finite connected $4$-uniform hypergraph.
The single function
\[
f(s)=\frac{1}{14}
\]
is independent of $H$ and satisfies $f(s)=o(s)$.
Thus the definition of $q(4)$ associated with
\eqref{tauHgeneral} gives
\[
q(4)\leq \frac{3}{14}.
\]

For the reverse inequality, suppose that there were
a real number $q < \frac{3}{14}$ and a single function
$f(s)=o(s)$ such that
\[
\tau(H)\leq q\,s(H)+f(s(H))
\]
for every finite connected $4$-uniform hypergraph.
Applying this inequality to $H^{(k)}$, and using
\eqref{eq:main-sharpness-counts} and
\eqref{eq:main-sharpness-transversal}, would give
\[
\frac{6k+2}{28k+9}
\leq
q+\frac{f(28k+9)}{28k+9}.
\]
  Letting $k$ tend to infinity, the left-hand side  tends to $\frac{3}{14}$ and the final term on the right
tends to zero.
We would therefore obtain $\frac{3}{14}\leq q$, contrary
to $q<\frac{3}{14}$.

 Hence $q(4)\geq \frac{3}{14}$. Together with the upper bound already established, this proves that $q(4)=\frac{3}{14}$.
\end{proof}

 \subsection*{AI disclosure}
 The following AI disclosure is based on AI disclosures used and written by the author previously (with numerous parts taken verbatim 
 from previous AI disclosures used and written by the author). 

 Our solution above to 
 the Erd\H{o}s--Tuza problem is, as indicated above, based on our extensive interactions with GPT-6 Astra Pro, and this is 
 described in more detail below. All AI-generated suggestions were substantially revised, corrected, and independently verified by the 
 author, who assumes full responsibility for the mathematical content. The author's use of AI is fully in accordance with editorial standards 
 on the responsible, ethical, and transparent use of AI. 

 The author inputted a prompt into GPT-6 Astra Pro containing an equivalent version of the specified problem from Erd\H{o}s and Tuza's 
 reference (with an explicit attribution to Erd\H{o}s and Tuza's work), concluding with an explicit request that 
 GPT-6 Astra Pro solve the given problem. After {\tt 20m 29s} of thinking, GPT-6 Astra Pro provided a response beginning with
 the following, and provided a brief and rough outline of a potential proof: 
\begin{quote}
``I obtain 
\begin{equation*}
\boxed{ q(4) = \frac{3}{14}. }
\end{equation*}
 In fact, the argument gives the following stronger, sharp finite inequality... Every finite connected $4$-uniform
 hypergraph $H$, with $n$ vertices and $m$ edges, satisfies
\begin{equation*}
 \boxed{14\tau(H) \leq 3 (n + m) + 1.}
\end{equation*}
 Equality holds for infinitely many connected $4$-uniform hypergraphs.''
\end{quote}

 After extensive clarifications, corrections, revisions, suggestions, verifications, calculations, etc., through extensive discussions between 
 the author and GPT-6 Astra Pro, and after extensive and careful reviews of such discussions on the part of the author, this provided a 
 basis for the above solution to Erd\H{o}s and Tuza's problem, 
 with Figures \ref{illustratecritical} and \ref{illustratesix} 
 having been generated (via the {\tt tikz} package) by GPT-6 Astra Pro. 

\bibliographystyle{plain}
\bibliography{seprefe}

@incollection {ErdosTuza1995,
    AUTHOR = {Erd\H{o}s, Paul and Tuza, Zsolt},
     TITLE = {Vertex coverings of the edge set in a connected graph},
 BOOKTITLE = {Graph theory, combinatorics, and algorithms, {V}ol.\ 1, 2
              ({K}alamazoo, {MI}, 1992)},
    SERIES = {Wiley-Intersci. Publ.},
     PAGES = {1179--1187},
 PUBLISHER = {Wiley, New York},
      YEAR = {1995},
      ISBN = {0-471-30437-9},
   MRCLASS = {05C70},
  MRNUMBER = {1405893},
}

@article{HenningYeo2017Fractional,
  author   = {Henning, Michael A. and Yeo, Anders},
  title    = {A note on fractional disjoint transversals in hypergraphs},
  journal  = {Discrete Math.},
  fjournal = {Discrete Mathematics},
  volume   = {340},
  number   = {10},
  year     = {2017},
  pages    = {2349--2354},
  doi      = {10.1016/j.disc.2017.05.001},
  url      = {https://doi.org/10.1016/j.disc.2017.05.001}
}

@article{HenningYeo2024,
  author   = {Henning, Michael A. and Yeo, Anders},
  title    = {Transversals in regular uniform hypergraphs},
  journal  = {J. Graph Theory},
  fjournal = {Journal of Graph Theory},
  volume   = {105},
  number   = {3},
  year     = {2024},
  pages    = {468--485},
  doi      = {10.1002/jgt.23051},
  url      = {https://doi.org/10.1002/jgt.23051}
}

@article {HenningYeo2016,
    AUTHOR = {Henning, Michael A. and Yeo, Anders},
     TITLE = {Transversals in 4-uniform hypergraphs},
   JOURNAL = {Electron. J. Combin.},
  FJOURNAL = {Electronic Journal of Combinatorics},
    VOLUME = {23},
      YEAR = {2016},
    NUMBER = {3},
     PAGES = {Paper 3.50, 37},
      ISSN = {1077-8926},
   MRCLASS = {05C69 (05C65 05D15)},
  MRNUMBER = {3576298},
MRREVIEWER = {Anna\ A.\ Taranenko},
       DOI = {10.37236/5304},
       URL = {https://doi.org/10.37236/5304},
}

@article{HenningYeo2015TotalTransversals,
  author  = {Henning, Michael A. and Yeo, Anders},
  title   = {Total transversals in hypergraphs and their applications},
  journal = {SIAM Journal on Discrete Mathematics},
  volume  = {29},
  number  = {1},
  pages   = {309--320},
  year    = {2015},
  doi     = {10.1137/140951722}
}

@phdthesis{Alameda2021,
  author  = {Alameda, Joseph Stephen},
  title   = {Variations of zero forcing and power domination},
  school  = {Iowa State University},
  year    = {2021},
  type    = {Ph.D. dissertation},
  address = {Ames, Iowa, USA}
}

@article {LuWang2024,
    AUTHOR = {Lu, Yun-Shan and Wang, Hung-Lung},
     TITLE = {A note on the {T}uza constant {$c_ k$} for small {$k$}},
   JOURNAL = {Discrete Math.},
  FJOURNAL = {Discrete Mathematics},
    VOLUME = {347},
      YEAR = {2024},
    NUMBER = {2},
     PAGES = {Paper No. 113756, 8},
      ISSN = {0012-365X,1872-681X},
   MRCLASS = {05C65 (05C69)},
  MRNUMBER = {4658858},
       DOI = {10.1016/j.disc.2023.113756},
       URL = {https://doi.org/10.1016/j.disc.2023.113756},
}

@article{HenningLowensteinYeo2023,
  author   = {Henning, Michael A. and L{\"o}wenstein, Christian
              and Yeo, Anders},
  title    = {The {Tuza--Vestergaard} theorem},
  journal  = {SIAM J. Discrete Math.},
  fjournal = {SIAM Journal on Discrete Mathematics},
  volume   = {37},
  number   = {2},
  year     = {2023},
  pages    = {1275--1310},
  doi      = {10.1137/22M1475508},
  url      = {https://doi.org/10.1137/22M1475508}
}

@book {BresarHenningKlavzarRall2021,
    AUTHOR = {Bre\v{s}ar, Bo\v{s}tjan and Henning, Michael A. and Klav\v{z}ar,
              Sandi and Rall, Douglas F.},
     TITLE = {Domination games played on graphs},
    SERIES = {SpringerBriefs in Mathematics},
 PUBLISHER = {Springer, Cham},
      YEAR = {2021},
     PAGES = {x+122},
   MRCLASS = {05-02 (05C57 05C69 91A43)},
  MRNUMBER = {4251867},
       DOI = {10.1007/978-3-030-69087-8},
       URL = {https://doi.org/10.1007/978-3-030-69087-8},
}

@article{CaroTuza1991,
  author  = {Caro, Yair and Tuza, Zsolt},
  title   = {Improved lower bounds on {$k$}-independence},
  journal = {Journal of Graph Theory},
  volume  = {15},
  number  = {1},
  year    = {1991},
  pages   = {99--107},
  doi     = {10.1002/jgt.3190150110}
}

@article{BujtasHenningTuza2012,
  author  = {Bujt{\'a}s, Csilla and Henning, Michael A. and Tuza, Zsolt},
  title   = {Transversals and domination in uniform hypergraphs},
  journal = {European Journal of Combinatorics},
  volume  = {33},
  number  = {1},
  year    = {2012},
  pages   = {62--71},
  doi     = {10.1016/j.ejc.2011.08.002},
  url     = {https://doi.org/10.1016/j.ejc.2011.08.002}
}

@article{LoncWarno2013,
  author  = {Lonc, Zbigniew and Warno, Karolina},
  title   = {Minimum size transversals in uniform hypergraphs},
  journal = {Discrete Mathematics},
  volume  = {313},
  number  = {23},
  year    = {2013},
  pages   = {2798--2815},
  doi     = {10.1016/j.disc.2013.08.022}
}

@article {BujtasHenningTuza2016,
    AUTHOR = {Bujt\'{a}s, Csilla and Henning, Michael A. and Tuza, Zsolt},
     TITLE = {Transversal game on hypergraphs and the
              {$\frac{3}{4}$}-conjecture on the total domination game},
   JOURNAL = {SIAM J. Discrete Math.},
  FJOURNAL = {SIAM Journal on Discrete Mathematics},
    VOLUME = {30},
      YEAR = {2016},
    NUMBER = {3},
     PAGES = {1830--1847},
      ISSN = {0895-4801,1095-7146},
   MRCLASS = {05C65 (05C57 05C69)},
  MRNUMBER = {3546339},
MRREVIEWER = {Anne\ C.\ Sinko},
       DOI = {10.1137/15M1049361},
       URL = {https://doi.org/10.1137/15M1049361},
}

@article {Stehlik2006,
    AUTHOR = {Stehl\'{i}k, Mat\v{e}j},
     TITLE = {Minimal connected {$\tau$}-critical hypergraphs},
   JOURNAL = {Graphs Combin.},
  FJOURNAL = {Graphs and Combinatorics},
    VOLUME = {22},
      YEAR = {2006},
    NUMBER = {3},
     PAGES = {421--426},
      ISSN = {0911-0119,1435-5914},
   MRCLASS = {05C65},
  MRNUMBER = {2264863},
MRREVIEWER = {Reinhardt\ Euler},
       DOI = {10.1007/s00373-006-0656-1},
       URL = {https://doi.org/10.1007/s00373-006-0656-1},
}

@article {HenningYeo2021article,
    AUTHOR = {Henning, Michael A. and Yeo, Anders},
     TITLE = {A new upper bound on the total domination number in graphs
              with minimum degree six},
   JOURNAL = {Discrete Appl. Math.},
  FJOURNAL = {Discrete Applied Mathematics. The Journal of Combinatorial
              Algorithms, Informatics and Computational Sciences},
    VOLUME = {302},
      YEAR = {2021},
     PAGES = {1--7},
      ISSN = {0166-218X,1872-6771},
   MRCLASS = {05C69},
  MRNUMBER = {4273007},
MRREVIEWER = {Jos\'e\ Mar\'ia\ Sigarreta},
       DOI = {10.1016/j.dam.2021.05.033},
       URL = {https://doi.org/10.1016/j.dam.2021.05.033},
}

@article {MariettiTesta2008DCG,
    AUTHOR = {Marietti, Mario and Testa, Damiano},
     TITLE = {Cores of simplicial complexes},
   JOURNAL = {Discrete Comput. Geom.},
  FJOURNAL = {Discrete \& Computational Geometry. An International Journal
              of Mathematics and Computer Science},
    VOLUME = {40},
      YEAR = {2008},
    NUMBER = {3},
     PAGES = {444--468},
      ISSN = {0179-5376,1432-0444},
   MRCLASS = {05C10 (05C05)},
  MRNUMBER = {2443295},
MRREVIEWER = {Svante\ Linusson},
       DOI = {10.1007/s00454-008-9081-y},
       URL = {https://doi.org/10.1007/s00454-008-9081-y},
}

@article {HenningLowenstein2012,
    AUTHOR = {Henning, Michael A. and L\"{o}wenstein, Christian},
     TITLE = {Hypergraphs with large domination number and with edge sizes
              at least three},
   JOURNAL = {Discrete Appl. Math.},
  FJOURNAL = {Discrete Applied Mathematics. The Journal of Combinatorial
              Algorithms, Informatics and Computational Sciences},
    VOLUME = {160},
      YEAR = {2012},
    NUMBER = {12},
     PAGES = {1757--1765},
      ISSN = {0166-218X,1872-6771},
   MRCLASS = {05C65 (05C69)},
  MRNUMBER = {2921796},
       DOI = {10.1016/j.dam.2012.03.023},
       URL = {https://doi.org/10.1016/j.dam.2012.03.023},
}

@article {VazquezAvila2026,
    AUTHOR = {V\'{a}zquez-\'{A}vila, Adri\'{a}n},
     TITLE = {A note on {T}uza constant for the transversal number of
              intersecting uniform linear systems},
   JOURNAL = {RAIRO Oper. Res.},
  FJOURNAL = {RAIRO Operations Research},
    VOLUME = {60},
      YEAR = {2026},
    NUMBER = {4},
     PAGES = {2517--2523},
      ISSN = {2804-7303},
   MRCLASS = {05C65 (05C69)},
  MRNUMBER = {5125217},
       DOI = {10.1051/ro/2026085},
       URL = {https://doi.org/10.1051/ro/2026085},
}

@article{Tuza1990,
  author  = {Tuza, Zsolt},
  title   = {Covering all cliques of a graph},
  journal = {Discrete Mathematics},
  volume  = {86},
  number  = {1--3},
  year    = {1990},
  pages   = {117--126},
  doi     = {10.1016/0012-365X(90)90354-K}
}

@article {HenningYeo2025,
    AUTHOR = {Henning, Michael A. and Yeo, Anders},
     TITLE = {Extensions and applications of the {T}uza-{V}estergaard
              theorem},
   JOURNAL = {European J. Combin.},
  FJOURNAL = {European Journal of Combinatorics},
    VOLUME = {130},
      YEAR = {2025},
     PAGES = {Paper No. 104201, 29},
      ISSN = {0195-6698,1095-9971},
   MRCLASS = {05C69 (05C65)},
  MRNUMBER = {4926999},
MRREVIEWER = {Mohammad\ Reza\ Hooshmandasl},
       DOI = {10.1016/j.ejc.2025.104201},
       URL = {https://doi.org/10.1016/j.ejc.2025.104201},
}

@article{ChvatalMcDiarmid1992,
  author  = {Chv{\'a}tal, V. and McDiarmid, C.},
  title   = {Small transversals in hypergraphs},
  journal = {Combinatorica},
  volume  = {12},
  number  = {1},
  year    = {1992},
  pages   = {19--26},
  doi     = {10.1007/BF01191201}
}

@article {ThomasseYeo2007,
    AUTHOR = {Thomass\'{e}, St\'{e}phan and Yeo, Anders},
     TITLE = {Total domination of graphs and small transversals of
              hypergraphs},
   JOURNAL = {Combinatorica},
  FJOURNAL = {Combinatorica. An International Journal on Combinatorics and
              the Theory of Computing},
    VOLUME = {27},
      YEAR = {2007},
    NUMBER = {4},
     PAGES = {473--487},
      ISSN = {0209-9683,1439-6912},
   MRCLASS = {05C65 (05C69)},
  MRNUMBER = {2359829},
MRREVIEWER = {Bing\ Wei},
       DOI = {10.1007/s00493-007-2020-3},
       URL = {https://doi.org/10.1007/s00493-007-2020-3},
}

@article{LaiChang1990,
  author  = {Lai, Feng-Chu and Chang, Gerard J.},
  title   = {An upper bound for the transversal numbers of
             {4}-uniform hypergraphs},
  journal = {Journal of Combinatorial Theory, Series B},
  volume  = {50},
  number  = {1},
  year    = {1990},
  pages   = {129--133},
  doi     = {10.1016/0095-8956(90)90101-5}
}

@mastersthesis{Wu2023,
  author  = {Wu, Zong-Han},
  title   = {Blocking sets of hypergraphs},
  school  = {National Yang Ming Chiao Tung University},
  type    = {Master's thesis},
  address = {Taiwan},
  year    = {2023},
  month   = jun,
  note    = {Department of Applied Mathematics}
}

@incollection {HenningYeo2021incollection,
    AUTHOR = {Henning, Michael A. and Yeo, Anders},
     TITLE = {Domination and total domination in hypergraphs},
 BOOKTITLE = {Structures of domination in graphs},
    SERIES = {Dev. Math.},
    VOLUME = {66},
     PAGES = {311--339},
 PUBLISHER = {Springer, Cham},
      YEAR = {2021},
      ISBN = {978-3-030-58892-2; 978-3-030-58891-5},
   MRCLASS = {05C69 (05C65)},
  MRNUMBER = {4252654},
       DOI = {10.1007/978-3-030-58892-2\_11},
       URL = {https://doi.org/10.1007/978-3-030-58892-2_11},
}

@article {BujtasHenningTuza2017,
    AUTHOR = {Bujt\'{a}s, Csilla and Henning, Michael A. and Tuza, Zsolt},
     TITLE = {Bounds on the game transversal number in hypergraphs},
   JOURNAL = {European J. Combin.},
  FJOURNAL = {European Journal of Combinatorics},
    VOLUME = {59},
      YEAR = {2017},
     PAGES = {34--50},
      ISSN = {0195-6698,1095-9971},
   MRCLASS = {05C57 (05C65 05C69 05D15)},
  MRNUMBER = {3546901},
MRREVIEWER = {Baoyindureng\ Wu},
       DOI = {10.1016/j.ejc.2016.07.003},
       URL = {https://doi.org/10.1016/j.ejc.2016.07.003},
}

@article{HenningYeo2021Affine,
  author   = {Henning, Michael A. and Yeo, Anders},
  title    = {Affine planes and transversals in 3-uniform linear hypergraphs},
  journal  = {Graphs Combin.},
  fjournal = {Graphs and Combinatorics},
  volume   = {37},
  number   = {3},
  year     = {2021},
  pages    = {867--890},
  doi      = {10.1007/s00373-021-02285-x},
  url      = {https://doi.org/10.1007/s00373-021-02285-x}
}

@article {MariettiTesta2008EJC,
    AUTHOR = {Marietti, Mario and Testa, Damiano},
     TITLE = {A uniform approach to complexes arising from forests},
   JOURNAL = {Electron. J. Combin.},
  FJOURNAL = {Electronic Journal of Combinatorics},
    VOLUME = {15},
      YEAR = {2008},
    NUMBER = {1},
     PAGES = {Research Paper 101, 18},
      ISSN = {1077-8926},
   MRCLASS = {05C10 (05C05 52B70 57Q05)},
  MRNUMBER = {2426164},
MRREVIEWER = {Alberto\ Cavicchioli},
       DOI = {10.37236/825},
       URL = {https://doi.org/10.37236/825},
}

@article {ChenChen2024,
    AUTHOR = {Chen, Zi-An and Chen, Bin},
     TITLE = {An upper bound for the transversal number of connected
              {$k$}-uniform hypergraphs},
   JOURNAL = {J. Oper. Res. Soc. China},
  FJOURNAL = {Journal of the Operations Research Society of China},
    VOLUME = {12},
      YEAR = {2024},
    NUMBER = {3},
     PAGES = {829--835},
      ISSN = {2194-668X,2194-6698},
   MRCLASS = {05C65 (05C70)},
  MRNUMBER = {4779586},
       DOI = {10.1007/s40305-022-00445-1},
       URL = {https://doi.org/10.1007/s40305-022-00445-1},
}

@article {HenningYeo2021another,
    AUTHOR = {Henning, Michael A. and Yeo, Anders},
     TITLE = {Lower bounds on {T}uza constants for transversals in linear
              uniform hypergraphs},
   JOURNAL = {Discrete Appl. Math.},
  FJOURNAL = {Discrete Applied Mathematics. The Journal of Combinatorial
              Algorithms, Informatics and Computational Sciences},
    VOLUME = {304},
      YEAR = {2021},
     PAGES = {12--22},
      ISSN = {0166-218X,1872-6771},
   MRCLASS = {05C65 (05D15)},
  MRNUMBER = {4292084},
MRREVIEWER = {Anna\ A.\ Taranenko},
       DOI = {10.1016/j.dam.2021.07.004},
       URL = {https://doi.org/10.1016/j.dam.2021.07.004},
}

\end{document}